\documentclass[11pt]{article}

\usepackage{amsmath,amssymb,amsthm,mathtools}
\usepackage{microtype}
\usepackage{setspace}
\usepackage[compact]{titlesec}
\usepackage{typearea}
\usepackage{enumitem}
\usepackage{booktabs}
\usepackage{array,longtable}
\usepackage[dvipsnames]{xcolor}
\usepackage{tikz}
\usepackage{caption}
\DeclareCaptionFont{tenpoint}{\fontsize{10}{12}\selectfont}
\usepackage[breaklinks]{hyperref}
\usepackage[capitalise,nameinlink]{cleveref}
\usepackage{thmtools,thm-restate}

\makeatletter
\@ifundefined{newcounteralias}{}{%
    \renewcommand\thmt@autorefsetup{%
        \@xa\def\csname\thmt@envname autorefname\@xa\endcsname\@xa{\thmt@thmname}%
    }%
}
\makeatother

\usepackage[ruled,vlined,linesnumbered,algonl]{algorithm2e}
\Crefname{algocf}{Algorithm}{Algorithms}

\usetikzlibrary{arrows.meta,calc,decorations.pathreplacing,positioning}

\definecolor{rakeblue}{RGB}{34,96,153}
\definecolor{rakeorange}{RGB}{184,99,24}
\definecolor{rakered}{RGB}{161,50,62}
\tikzset{
    rake tree/.style={draw=black!55,line width=0.7pt,line cap=round,line join=round},
    rake first/.style={draw=rakeblue,draw opacity=0.8,line width=2.5pt,line cap=round,line join=round},
    rake second/.style={draw=rakeorange,draw opacity=0.8,line width=2.5pt,line cap=round,line join=round},
    rake remaining/.style={draw=rakered,densely dashed,line width=1.25pt},
    rake gate/.style={circle,fill=black,inner sep=1.55pt},
    rake center/.style={rectangle,draw=rakeblue,fill=white,line width=0.85pt,inner sep=2pt},
    rake other center/.style={rectangle,draw=rakeorange,fill=white,line width=0.85pt,inner sep=2pt},
    rake label/.style={font=\small,align=center,inner sep=2pt},
    rake note/.style={font=\footnotesize,align=center,inner sep=2pt},
    rake arrow/.style={-{Stealth[length=2mm]},draw=black!65,line width=0.7pt},
    rake cut/.style={draw=black!65,densely dotted,line width=0.8pt},
    rake brace/.style={decorate,decoration={brace,amplitude=4pt},draw=black!60},
    rake box/.style={draw=black!30,rounded corners=2pt,fill=black!2,inner sep=6pt,align=center,font=\small}
}

\tikzset{
    v/.style={circle, fill=black, inner sep=0pt, minimum size=5pt},
    vs/.style={circle, fill=black, inner sep=0pt, minimum size=3pt}
}
\newcommand{\rake}[5]{
    \pgfmathsetmacro{\l}{-1*#1} 
    \pgfmathsetmacro{\r}{(#5-1)*(#3+1)+#2} 
    
    \draw (\l,0) -- (\r,0); 
    \foreach \x in {\l,...,\r} { 
        \node[v] at (\x,0) {};
    }

    \foreach \t in {1,...,#5} {
        \pgfmathsetmacro{\tx}{(#3+1)*(\t-1)}
        \pgfmathsetmacro{\ty}{#4-1}
        \draw (\tx,0) -- (\tx,\ty);
        \foreach \y in {1,...,\ty} {
            \node[v] at (\tx,\y) {};
        }
    }
}
\newcommand{\smallrake}[5]{
    \pgfmathsetmacro{\l}{-1*#1} 
    \pgfmathsetmacro{\r}{(#5-1)*(#3+1)+#2} 
    
    \draw (\l,0) -- (\r,0); 
    \foreach \x in {\l,...,\r} { 
        \node[vs] at (\x,0) {};
    }

    \foreach \t in {1,...,#5} {
        \pgfmathsetmacro{\tx}{(#3+1)*(\t-1)}
        \pgfmathsetmacro{\ty}{#4-1}
        \draw (\tx,0) -- (\tx,\ty);
        \foreach \y in {1,...,\ty} {
            \node[vs] at (\tx,\y) {};
        }
    }
}

\typearea{14}

\hypersetup{
    colorlinks=true,
    citecolor=blue,
    linkcolor=blue,
    urlcolor=black
}

\allowdisplaybreaks

\newtheorem{theorem}{Theorem}[section]
\newtheorem{lemma}[theorem]{Lemma}
\newtheorem{proposition}[theorem]{Proposition}

\theoremstyle{definition}
\newtheorem{definition}[theorem]{Definition}

\theoremstyle{remark}

\newcommand{\mailto}[1]{\href{mailto:#1}{\texttt{#1}}}
\newcommand{\abs}[1]{\left\lvert #1 \right\rvert}
\newcommand{\ceil}[1]{\left\lceil #1 \right\rceil}
\newcommand{\floor}[1]{\left\lfloor #1 \right\rfloor}

\DeclareMathOperator{\dist}{dist}

\title{The Burning Number Conjecture for Rakes}
\author{
    Matthew Eichhorn\thanks{Cornell University. Email: \mailto{meichhorn@cornell.edu}.} \and
    Ian Zhang\thanks{Duke University. Email: \mailto{ian.zhang@duke.edu}.} \and
    Olga Zhukova\thanks{Cornell University. Email: \mailto{ovz3@cornell.edu}.}  \and
}

\date{\today}

\hypersetup{
    pdftitle={The Burning Number Conjecture for Rakes},
    pdfauthor={Matthew Eichhorn and Ian Zhang and Olga Zhukova}
}

\begin{document}
    \maketitle

    \begin{abstract}
    The Burning Number Conjecture~\cite{BJR16} states that every connected graph on $N$ vertices can be burned in at most $\ceil{\sqrt{N}}$ rounds. We prove the conjecture for a family of trees that we call \emph{rakes}. Such a tree consists of a path, called the \emph{spine}, with paths of equal length, called \emph{teeth}, that are attached to the spine at equally spaced vertices. Furthermore, we give an algorithm for constructing a burning sequence of at most $\ceil{\sqrt{N}}$ rounds that runs in time $O(N)$.
\end{abstract}

    \section{Introduction}\label{sec:introduction}

Graph burning is a model of information spreading through a network introduced by
Bonato, Janssen, and Roshanbin~\cite{BJR16}.
Initially, all vertices in the graph are unburned.
In each round, we ignite one unburned vertex, while fire spreads from previously burned vertices to their neighbors.
The \emph{burning number} $b(G)$ is the minimum number of rounds needed to burn every vertex of a graph $G$.

The \emph{Burning Number Conjecture}~\cite{BJR16} states that every connected graph $G$ on $N$ vertices satisfies
\[
    b(G) \le \ceil{\sqrt{N}}.
\]
It suffices to prove the conjecture for trees
since a burning sequence for any spanning tree also burns the original graph.
Norin and Turcotte~\cite{NT24} proved the asymptotic bound $b(G) \le (1 + o(1))\sqrt{N}$
for all connected graphs, but the exact conjectured bound remains open in general.
The conjecture has been established for several tree classes, including spiders~\cite{DDSSS18,BL19},
caterpillars~\cite{HKT20}, and combs~\cite{Pec26}.

\subsection{Our result}

We prove the conjecture for a family of trees, which we call \emph{rakes}.
Begin with a path, called the \emph{spine}.
At equally spaced vertices of the spine, attach paths of a common length, called \emph{teeth}.
The spine may extend beyond the first and last attachment vertices, forming two \emph{endpoint tails}.
These tails may have different lengths, but each must be shorter than the spacing between adjacent teeth.
The class of rakes consists of all graphs with the above structure.
Our main theorem shows that all rakes satisfy the Burning Number Conjecture.

Our theorem significantly extends the result of Peca-Medlin~\cite{Pec26},
who proved that the Burning Number Conjecture holds for \emph{combs}.
In a comb, \emph{every} spine vertex has a tooth of the same length.
In contrast, our definition allows us to insert any common number of vertices between consecutive teeth on the spine.
To handle these gaps, we develop several new techniques that we hope will be useful
in further work on graph burning.

\subsection{Related work}

There has been a long line of research that proves the Burning Number Conjecture
for particular classes of trees.
Hiller, Koster, and Triesch~\cite{HKT20} proved the conjecture for caterpillars and for all $2$-caterpillars,
in which every vertex is at distance at most two from a spine path.
Cox, Messinger, and Ojakian~\cite{CMO25} proved the conjecture for trees
whose vertices all lie at most any distance of $p$ from the spine,
provided the tree has at least $16(4p^3 + 2p^2 + 4p)^2p^2$ vertices.
These classes allow subtrees to attach anywhere along the spine and branch arbitrarily,
provided every vertex remains within the prescribed distance of the spine.

Other results restrict the number or arrangement of branching vertices.
The conjecture holds for spiders, which have a single vertex of degree greater than two~\cite{DDSSS18,BL19}.
Tan and Teh established burnability bounds for double spiders,
whose two branching vertices are adjacent~\cite{TT23}.
Another line of work limits the number of degree-$2$ vertices.
Murakami~\cite{Mur24} proved the conjecture for trees without any degree-$2$ vertices.
Ning, Jin, and Zhang~\cite{NJZ26} extended this to trees on $N$ vertices with at most
$\floor{\sqrt{N - 1}}$ degree-$2$ vertices.

The algorithmic literature studies the separate problem of minimizing the length of a burning schedule.
This problem is computationally hard even on trees of maximum degree three~\cite{BBJRR17}
and on caterpillars~\cite{HKT20}.
Lieskovsk\'y~\cite{Lie25} gave a deterministic $2.314$-approximation algorithm for general graphs.
Polynomial-time approximation schemes are known for graphs of bounded treewidth~\cite{LS22a}
and for graphs of bounded clique-width~\cite{AAG25}.
These algorithms approximate the optimal burning number, whereas our construction guarantees
at most $\ceil{\sqrt{N}}$ rounds for rakes.

    \section{Preliminaries}\label{sec:preliminaries}

In this section, we first formally define the class of rakes and state our main theorem.
We then introduce a few standard lemmas used in graph burning.

\subsection{Rakes}

\begin{definition}[Rake]
    \label{def:generalized_rake}
    Rakes are a structured family of trees parametrized by five integers $R(a, b, c, m, n)$
    with $0 \leq a \leq b \leq c$ and $m, n \geq 1$.
    The rake consists of a distinguished \emph{spine} path of $a + b + n + c(n - 1)$ vertices.
    We refer to $n$ of these spine vertices $g_0, \dots, g_{n - 1}$, labeled from left to right, as \emph{gates},
    where $a$ vertices are left of $g_0$, $b$ vertices are right of $g_{n - 1}$,
    and $c$ vertices lie between each consecutive pair of gates. Off of each gate,
    there is a path of $m - 1$ vertices expanding away from the spine called a \emph{tooth}.
\end{definition}

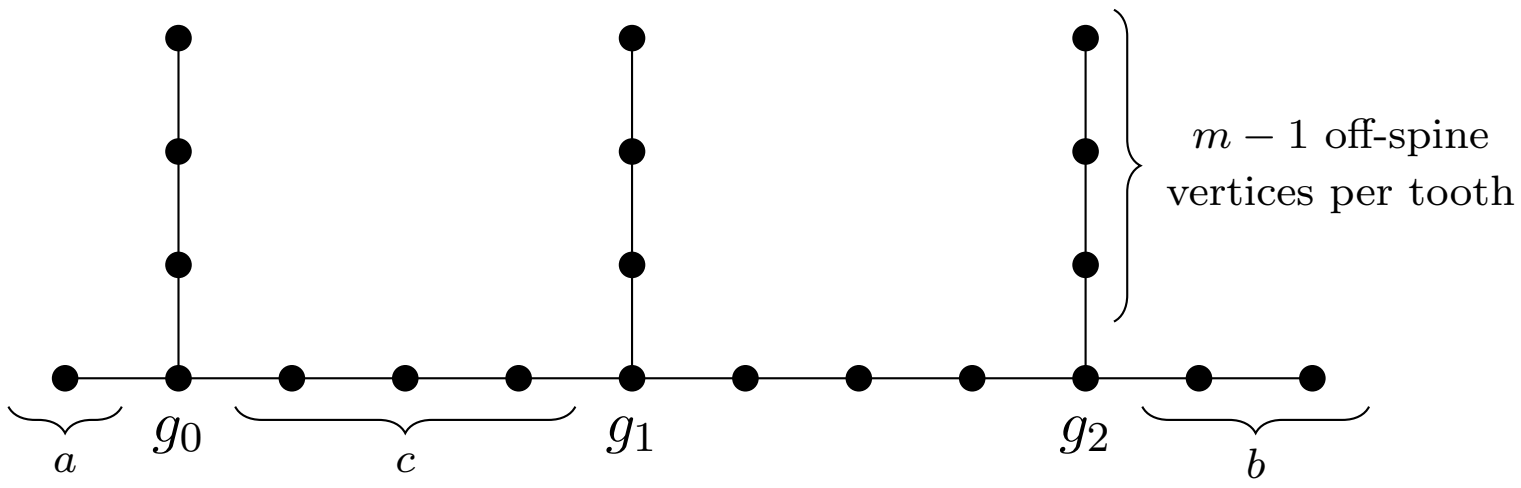
\begin{figure}[tbp]
    \centering
    \begin{tikzpicture}[scale=0.75]
        \pgfmathsetmacro{\a}{1}
        \pgfmathsetmacro{\b}{2}
        \pgfmathsetmacro{\c}{3}
        \pgfmathsetmacro{\m}{4}
        \pgfmathsetmacro{\n}{3}

        \rake{\a}{\b}{\c}{\m}{\n}

        \pgfmathsetmacro{\gmax}{\n-1}
        \foreach \g in {0,...,\gmax} {
            \node at (\g*\c+\g,-0.5) {$g_\g$};
        }

        \draw[decorate,decoration={brace,mirror,amplitude=5pt}] (-1*\a-0.5,-0.25) -- (-0.5,-0.25);
        \node at (-0.5*\a-0.5,-0.75) {\scriptsize $a$};
        \draw[decorate,decoration={brace,mirror,amplitude=5pt}] (\r-\b+0.5,-0.25) -- (\r+0.5,-0.25);
        \node at (\r-0.5*\b+0.5,-0.75) {\scriptsize $b$};
        \draw[decorate,decoration={brace,mirror,amplitude=5pt}] (0.5,-0.25) -- (\c+0.5,-0.25);
        \node at (0.5*\c+0.5,-0.75) {\scriptsize $c$};

        \draw[decorate,decoration={brace,mirror,amplitude=5pt}] (\r-\b+0.25,0.5) -- (\r-\b+0.25,\m-0.75);
        \node at (\r-\b+0.25+2,0.5*\m+0.125) {\scriptsize $m-1$ off-spine};
        \node at (\r-\b+0.25+2,0.5*\m-0.375) {\scriptsize vertices per tooth};
    \end{tikzpicture}
    \caption{The rake $R(1,2,3,4,3)$, which has of a \textit{spine} of $12$ vertices including $n=3$ \textit{gates}: $g_0$, $g_1$, and $g_2$. $a=1$ vertex on the spine appears to the left of $g_0$, and $b=2$ vertices on the spine appear to the right of $g_2$. $c=3$ vertices appear between consecutive gates. In addition to the spine, the rake has $n=3$ \textit{teeth} of length $m=4$ (including their gates).}
    \label{fig:rake_params}
\end{figure}

\Cref{fig:rake_params} illustrates a rake.

Accounting for the vertices on the spine and its $n$ disjoint teeth, the rake $R(a, b, c, m, n)$ has a total of
\begin{equation}
    \label{eq:rake_order}
    N = nm + (n - 1)c + a + b
\end{equation}
vertices. We prove the following bound for every permitted choice of the parameters.
\begin{theorem}[Main theorem]
    \label{thm:main}
    Every rake $G = R(a, b, c, m, n)$ satisfies
    \[
        b(G) \le \ceil{\sqrt{N}}.
    \]
    Moreover, a burning sequence of at most this length can be constructed in $O(N)$ time.
\end{theorem}

In~\Cref{app:tightness}, we also show an example of an infinite tight family of rakes,
where the burning number is exactly $b(G) = \ceil{\sqrt{N}}$.

\subsection{From burning schedules to ball covers}

For a vertex $v$ and a nonnegative integer $r$, write
\[
    B_r(v) \coloneq \{u \in V(G) : \dist(u, v) \le r\}
\]
for the ball of radius $r$ around $v$.

\begin{lemma}[Ball-cover characterization~{\cite[Corollary~3]{BJR16}}]
    \label{lem:ball_cover}
    For a nonempty graph $G$ and an integer $k \ge 1$, we have $b(G) \le k$ if and only if
    there are vertices $v_0, v_1, \dotsc, v_{k - 1}$ such that
    \[
        V(G) = \bigcup_{r = 0}^{k - 1} B_r(v_r).
    \]
    A cover of this form can be converted into a burning schedule in polynomial time.
\end{lemma}

To obtain the schedule, process the centers in decreasing order of radius,
replacing an already-burning proposed center by any unburned vertex and stopping if none remains.
Unused radii may be assigned arbitrary centers, and an empty remainder needs no further balls.

Our constructions often choose a subtree to cover before locating its center.
The standard center property gives two sufficient conditions for such a cover;
see also~\cite[proof of Lemma~13]{BBBCKPR23}.

\begin{lemma}[Centers of trees]
    \label{lem:tree_center}
    Let $r$ be a nonnegative integer.
    A nonempty tree of diameter at most $2r$ has a vertex whose radius-$r$ ball covers the tree.
    In particular, this holds for every tree of order at most $2r + 1$.
\end{lemma}

A middle vertex of a longest path supplies the center and can be found in polynomial time.
The order condition suffices because a tree of order at most $2r + 1$ has diameter at most $2r$.
Distances within a subtree of a rake agree with distances in the rake,
so this center is also valid for the ball cover of the original tree.

We call $2r + 1$ the \emph{path capacity} of radius $r$.

    \section[Main Proof Structure and Reductions]
        {Main Proof Structure and Reductions} \label{sec:proof_overview}

We prove~\Cref{thm:main} by combining several different algorithms depending on the value of $m$ in relation to the other parameters. For the input rake $G$ of order $N$, let $k = \ceil{\sqrt{N}}$; the available balls have radii $0, 1, \dotsc, k - 1$. The four constructions are as follows.

\begin{center}
    \begin{tabular}{@{}lll@{}}
        \toprule
        Range of $m$ & Construction & Result \\
        \midrule
        $m > 2k$ & Shorten every tooth equally & \Cref{lem:shorten_teeth} \\
        $\max\{2k - a, 2(k - n)\} \le m \le 2k$
            & Two balls per tooth & \Cref{lem:paired} \\
        $2k - a \le m < 2(k - n)$ & One ball per tooth & \Cref{lem:one_ball} \\
        $m < 2k - a$ & Delete a terminal portion & \Cref{lem:terminal_deletion} \\
        \bottomrule
    \end{tabular}
\end{center}

The first algorithm handles the case where the teeth are sufficiently long: $m > 2k$. In this case, we can assign two balls to burn vertices on each tooth without reaching the spine. The resulting graph either admits an immediate burning strategy, or it is a smaller rake that can be handled inductively. This construction is formalized in~\Cref{sec:tooth_shortening}.

\begin{restatable}[Shortening the teeth]{lemma}{shortenteeth} \label{lem:shorten_teeth}
    Suppose that $G=R(a,b,c,m,n)$ is a rake with $m > 2k$. Then, either the available balls cover $G$, or the largest $2n$ balls cover a positive, equal number of vertices
    at the tip of every tooth, leaving a nonempty rake $G'$ of order at most $(k - 2n)^2$.
\end{restatable}

Our second algorithm handles the case where the teeth are sufficiently short: $m < 2k - a$. In this case, the largest balls can be used to cover a subset of the rake's teeth, leaving behind a smaller rake, and we can again proceed inductively. This construction is formalized in~\Cref{sec:terminal_deletion}

\begin{restatable}[Removing a terminal portion]{lemma}{terminaldeletion} \label{lem:terminal_deletion}
    Suppose that $G=R(a,b,c,m,n)$ is a rake with $m < 2k - a$. Then either the available balls cover $G$, or the largest $t$ balls, for some $1 \le t < k$, cover a terminal portion whose deletion leaves a smaller nonempty rake $G'$ of order at most $(k - t)^2$.
\end{restatable}

The remaining two cases cover the intermediary values of $m$, in which one ball is insufficient to fully cover a terminal tooth but two non-overlapping balls assigned to a tooth would burn additional vertices on the spine. In these cases, our inductive argument would not work; instead, we provide algorithms to directly cover the entire rake in~\Cref{sec:one_ball_teeth,sec:paired_teeth}.

\begin{restatable}{lemma}{pairedcover} \label{lem:paired}
    Suppose that $G=R(a,b,c,m,n)$ is a rake with $\max\{2k - a, 2(k - n)\} \le m \le 2k$. Then, the available radii cover $G$.
\end{restatable}

\begin{restatable}{lemma}{oneballcover} \label{lem:one_ball}
    Suppose that $G=R(a,b,c,m,n)$ is a rake with $2k - a \le m \le 2(k - n)$. Then, the available radii cover $G$.
\end{restatable}

We can combine the above lemmas to prove our main theorem.

\begin{proof}[Proof of~\Cref{thm:main}]
    We prove by strong induction on $k$ that the radii $0, 1, \dotsc, k - 1$
    cover every rake of order at most $k^2$. As our base case, when $k = 1$, the rake has one vertex and the radius-$0$ ball covers it.

    Now consider a rake $G$ with $k > 1$. We'll perform case work based on the value of $m$. 

    If $m > 2k$, Apply~\Cref{lem:terminal_deletion}. If this fully covers $G$, we are done. Otherwise, we appeal to the inductive hypothesis to cover the remaining graph $G'$ with $|G'| \leq (k - 2n)^2$ with the balls of radii $0, \hdots, k-2n-1$.  

    If $m < 2k - a$, apply~\Cref{lem:terminal_deletion}. If this fully covers $G$, we are done. Otherwise, we appeal to the inductive hypothesis to cover the remaining graph $G'$ with $|G'| \leq (k - t)^2$ with the balls of radii $0, \hdots, k-t-1$. 

    It remains to consider $2k - a \le m \le 2k$. If $m < 2(k - n)$, apply~\Cref{lem:one_ball}. Otherwise, if $m \ge 2(k - n)$, apply~\Cref{lem:paired}. These cases exhaust all values of $m$, completing the induction. Taking $k = \ceil{\sqrt{N}}$ and applying~\Cref{lem:ball_cover} gives the asserted burning-number bound.

    The proof also gives the polynomial-time algorithm claimed in the theorem.
    For an input of order $N$, take $k = \ceil{\sqrt{N}}$; all later budgets are at most $k$.
    Each construction makes integer comparisons, places consecutive intervals,
    and finds centers of explicitly described subtrees by longest-path traversals.
    Every recursive reduction spends at least one radius, so there are at most $k$ such steps.
    The path-forest and caterpillar algorithms
    in~\Cref{app:path_forest,app:caterpillar} also assign at least one unused radius at each step.
    The only temporary extension is a block whose order is at most the current budget squared,
    and hence at most $k^2 = O(N)$.
    Thus all constructions use polynomially many operations on trees of order $O(N)$.
    The conversion after~\Cref{lem:ball_cover} then produces the burning sequence in polynomial time.
\end{proof}

The remainder of this section proves the reductions given in~\Cref{lem:shorten_teeth,lem:terminal_deletion}.

\subsection{Shortening every tooth equally}
\label{sec:tooth_shortening}

When $m > 2k$, a pair with total path capacity $2k$ can cover a path at a tooth tip without reaching the gate. Deleting equally many vertices from the tip of each tooth leaves a smaller rake. We choose the pairs so that either the remaining rake can be inducted on, or the teeth become short enough to finish without induction on the rake.

\shortenteeth*

\begin{proof}
    We will pair the $n$ largest balls with a consecutive interval of $n$ smaller balls, producing $n$ pairs of equal path capacity. These pairs will cover an equal number of vertices at the tip of each tooth in $G$, leaving a rake with shorter teeth.

    First, we note that there are enough balls to execute this strategy. Since $m > 2k$, the teeth contain $nm > 2kn$ vertices, so $k^2 \geq N \geq nm > 2kn$ implies $k > 2n$. 
    
    Now, we will form $n$ pairs of balls to assign to each tooth. Each of the $n$ largest balls with radii $\{k - 1, \dots, k - n\}$ is assigned to a distinct pair. We pair these with the balls of radii $\{j, \dots, j + n - 1\}$ so that the radii in each pair sum to $k + j - 1$. We select $j$ to be the largest radius such that:
    \begin{enumerate}
        \item[(1)] \quad $j + n - 1 < k - n$, ensuring that the $2n$ balls have distinct radii,
        \item[(2)] \quad $2(j + k) < m$, ensuring that no pair covers vertices beyond its assigned tooth.
    \end{enumerate}
    Given these restrictions, the pairings of radii are as follows:
    \begin{align*}
        (j, k - 1), (j + 1, k - 2), \dots, (j + n - 1, k - n).
    \end{align*}

    Next, we assign one pair to each tooth and place the two balls consecutively on the $2(j + k)$ vertices farthest from the tooth's gate. Every gate remains uncovered because $2(j + k) < m$. Now, we consider two cases:

    \begin{description}
        \item[Case 1: $j = k - 2n$] 
    \end{description}
    The chosen pairs use precisely the $2n$ largest balls. The unused balls have radii $0, 1, \dots, k - 2n - 1$, so the order of $G'$ is at most $(k - 2n)^2$. Deleting the covered portions removes $2n(j + k)$ vertices and spends exactly $2n(j + k)$ of the path capacity. Since $N \leq k^2$, the order of the remaining rake $G'$ is bounded by the total path capacity of the unused radii. Its teeth have order $m - 2(j + k)$, and the spine and endpoint tails remain unchanged. Thus, we are left with a consecutive sequence of balls with radii starting from $0$ and a rake whose order is bounded by the total path capacity of the unused balls, meaning that $G'$ can be covered due to the strong inductive hypothesis from the proof of \cref{thm:main}.

    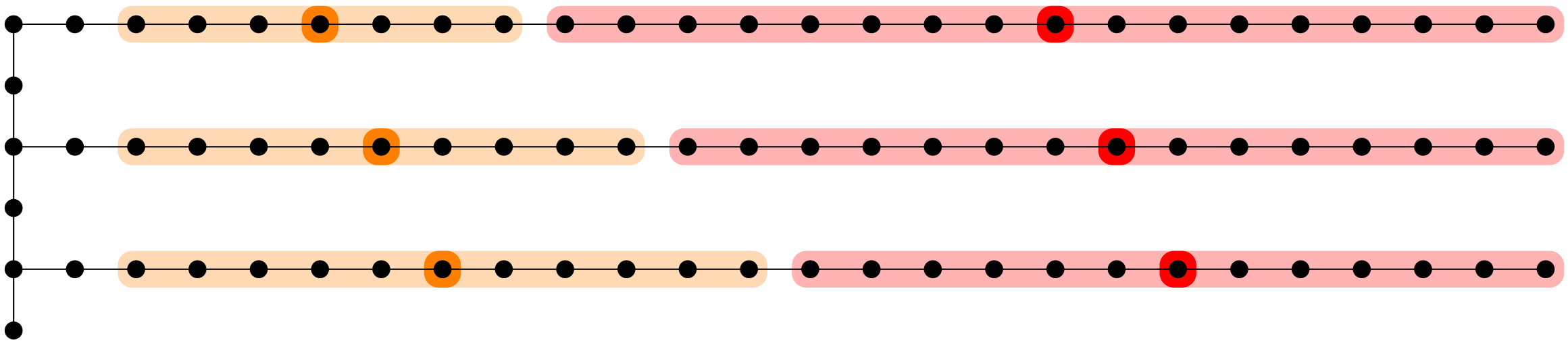
\begin{figure}[tbp]
    \centering
    \begin{tikzpicture}[scale=0.6, rotate=-90]
        \fill[red!30,rounded corners=4pt] (-0.3,25.3) -- (0.3,25.3) -- (0.3,8.7) -- (-0.3,8.7) -- cycle;
        \fill[red,rounded corners=4pt] (-0.3,17.3) -- (0.3,17.3) -- (0.3,16.7) -- (-0.3,16.7) -- cycle;
        \fill[red!30,rounded corners=4pt] (1.7,25.3) -- (2.3,25.3) -- (2.3,10.7) -- (1.7,10.7) -- cycle;
        \fill[red,rounded corners=4pt] (1.7,18.3) -- (2.3,18.3) -- (2.3,17.7) -- (1.7,17.7) -- cycle;
        \fill[red!30,rounded corners=4pt] (3.7,25.3) -- (4.3,25.3) -- (4.3,12.7) -- (3.7,12.7) -- cycle;
        \fill[red,rounded corners=4pt] (3.7,19.3) -- (4.3,19.3) -- (4.3,18.7) -- (3.7,18.7) -- cycle;
        \fill[orange!30,rounded corners=4pt] (3.7,12.3) -- (4.3,12.3) -- (4.3,1.7) -- (3.7,1.7) -- cycle;
        \fill[orange,rounded corners=4pt] (3.7,7.3) -- (4.3,7.3) -- (4.3,6.7) -- (3.7,6.7) -- cycle;
        \fill[orange!30,rounded corners=4pt] (1.7,10.3) -- (2.3,10.3) -- (2.3,1.7) -- (1.7,1.7) -- cycle;
        \fill[orange,rounded corners=4pt] (1.7,6.3) -- (2.3,6.3) -- (2.3,5.7) -- (1.7,5.7) -- cycle;
        \fill[orange!30,rounded corners=4pt] (-0.3,8.3) -- (0.3,8.3) -- (0.3,1.7) -- (-0.3,1.7) -- cycle;
        \fill[orange,rounded corners=4pt] (-0.3,5.3) -- (0.3,5.3) -- (0.3,4.7) -- (-0.3,4.7) -- cycle;
        \rake{0}{1}{1}{26}{3}
    \end{tikzpicture}
    \caption{The rake $R(0,1,1,26,3)$, which has $N = 81$ and $k=9$ falls into Case 1 of Lemma~\ref{lem:shorten_teeth}. We can pair up the $2n = 6$ largest balls to burn $24$ vertices at the end of each tooth, leaving the rake $R(0,1,1,2,3)$ to burn with the 3 smallest balls.}
    \label{fig:tooth_shortening_case_1}
\end{figure}

    \begin{description}
        \item[Case 2: $j < k - 2n$] 
    \end{description}

    Otherwise, $j$ is the largest radius satisfying $2(j + k) < m$ and $j < k - 2n$, meaning that $2(j + k + 1)\geq m$. If not, $j' = j + 1$ would satisfy $j' + n - 1 < k - n$ and $2(j' + k) < m$, contradicting $j$ being the largest radius meeting the given conditions. Since $2(j + k + 1) \geq m$ and $2(j + k) < m$, $1 \leq m - 2(j + k)\leq 2$. Thus, the teeth of $G'$ have length at most two, so $G'$ is an ordinary caterpillar: all vertices outside of its spine are leaves. Its unused balls need not be consecutive, but their total path capacity exceeds $G'$s order.
    \Cref{lem:arbitrary_caterpillar}, proved in~\Cref{app:caterpillar},
    shows that the unused balls cover the remaining tree.
    Together with the balls already placed at each tooth tip, they cover $G$.
    \Cref{fig:tooth_shortening_case_1,fig:tooth_shortening_case_2a} depict the equal deletions and the possibilities given by the value of $j$.
    \begin{figure}[tbp]
    \centering
    \begin{tikzpicture}[scale=0.3, rotate=-90]
        \fill[red!30,rounded corners=2pt] (-0.3,16.3) -- (0.3,16.3) -- (0.3,1.7) -- (-0.3,1.7) -- cycle;
        \fill[red,rounded corners=2pt] (-0.3,9.3) -- (0.3,9.3) -- (0.3,8.7) -- (-0.3,8.7) -- cycle;
        \fill[red!30,rounded corners=2pt] (4.7,16.3) -- (5.3,16.3) -- (5.3,3.7) -- (4.7,3.7) -- cycle;
        \fill[red,rounded corners=2pt] (4.7,10.3) -- (5.3,10.3) -- (5.3,9.7) -- (4.7,9.7) -- cycle;
        \fill[red!30,rounded corners=2pt] (9.7,16.3) -- (10.3,16.3) -- (10.3,5.7) -- (9.7,5.7) -- cycle;
        \fill[red,rounded corners=2pt] (9.7,11.3) -- (10.3,11.3) -- (10.3,10.7) -- (9.7,10.7) -- cycle;
        \fill[orange!30,rounded corners=2pt] (9.7,5.3) -- (10.3,5.3) -- (10.3,0.7) -- (9.7,0.7) -- cycle;
        \fill[orange,rounded corners=2pt] (9.7,3.3) -- (10.3,3.3) -- (10.3,2.7) -- (9.7,2.7) -- cycle;
        \fill[orange!30,rounded corners=2pt] (4.7,3.3) -- (5.3,3.3) -- (5.3,0.7) -- (4.7,0.7) -- cycle;
        \fill[orange,rounded corners=2pt] (4.7,2.3) -- (5.3,2.3) -- (5.3,1.7) -- (4.7,1.7) -- cycle;
        \fill[orange,rounded corners=2pt] (-0.3,1.3) -- (0.3,1.3) -- (0.3,0.7) -- (-0.3,0.7) -- cycle;

        \fill[blue!30,rounded corners=2pt] (-2.3,-0.3) -- (6.3,-0.3) -- (6.3,0.3) -- (-2.3,0.3) -- cycle;
        \fill[blue!70,rounded corners=2pt] (1.7,-0.3) -- (2.3,-0.3) -- (2.3,0.3) -- (1.7,0.3) -- cycle;
        \fill[blue!30,rounded corners=2pt] (6.7,-0.3) -- (13.3,-0.3) -- (13.3,0.3) -- (6.7,0.3) -- cycle;
        \fill[blue!70,rounded corners=2pt] (9.7,-0.3) -- (10.3,-0.3) -- (10.3,0.3) -- (9.7,0.3) -- cycle;
        \smallrake{2}{3}{4}{17}{3}
    \end{tikzpicture}
    \hspace{60pt}
    \begin{tikzpicture}[scale=0.3, rotate=-90]
        \fill[red!30,rounded corners=2pt] (-0.3,17.3) -- (0.3,17.3) -- (0.3,2.7) -- (-0.3,2.7) -- cycle;
        \fill[red,rounded corners=2pt] (-0.3,10.3) -- (0.3,10.3) -- (0.3,9.7) -- (-0.3,9.7) -- cycle;
        \fill[red!30,rounded corners=2pt] (4.7,17.3) -- (5.3,17.3) -- (5.3,4.7) -- (4.7,4.7) -- cycle;
        \fill[red,rounded corners=2pt] (4.7,11.3) -- (5.3,11.3) -- (5.3,10.7) -- (4.7,10.7) -- cycle;
        \fill[red!30,rounded corners=2pt] (9.7,17.3) -- (10.3,17.3) -- (10.3,6.7) -- (9.7,6.7) -- cycle;
        \fill[red,rounded corners=2pt] (9.7,12.3) -- (10.3,12.3) -- (10.3,11.7) -- (9.7,11.7) -- cycle;
        \fill[orange!30,rounded corners=2pt] (9.7,6.3) -- (10.3,6.3) -- (10.3,1.7) -- (9.7,1.7) -- cycle;
        \fill[orange,rounded corners=2pt] (9.7,4.3) -- (10.3,4.3) -- (10.3,3.7) -- (9.7,3.7) -- cycle;
        \fill[orange!30,rounded corners=2pt] (4.7,4.3) -- (5.3,4.3) -- (5.3,1.7) -- (4.7,1.7) -- cycle;
        \fill[orange,rounded corners=2pt] (4.7,3.3) -- (5.3,3.3) -- (5.3,2.7) -- (4.7,2.7) -- cycle;
        \fill[orange,rounded corners=2pt] (-0.3,2.3) -- (0.3,2.3) -- (0.3,1.7) -- (-0.3,1.7) -- cycle;

        \fill[blue!30,rounded corners=2pt] (-1.3,-0.3) -- (7.3,-0.3) -- (7.3,0.3) -- (-1.3,0.3) -- cycle;
        \fill[blue!30,rounded corners=2pt] (-0.3,0) -- (0.3,0) -- (0.3,1.3) -- (-0.3,1.3) -- cycle;
        \fill[blue!30,rounded corners=2pt] (4.7,0) -- (5.3,0) -- (5.3,1.3) -- (4.7,1.3) -- cycle;
        \fill[blue!70,rounded corners=2pt] (2.7,-0.3) -- (3.3,-0.3) -- (3.3,0.3) -- (2.7,0.3) -- cycle;
        \fill[blue!30,rounded corners=2pt] (7.7,-0.3) -- (12.3,-0.3) -- (12.3,0.3) -- (7.7,0.3) -- cycle;
        \fill[blue!70,rounded corners=2pt] (10.7,-0.3) -- (11.3,-0.3) -- (11.3,0.3) -- (10.7,0.3) -- cycle;
        \fill[blue!30,rounded corners=2pt] (9.7,0) -- (10.3,0) -- (10.3,1.3) -- (9.7,1.3) -- cycle;
        \smallrake{1}{2}{4}{18}{3}
    \end{tikzpicture}
    \caption{The rakes $R(2,3,4,17,3)$ (left) and $R(1,2,4,18,3)$ (right) both have $N=64$ and $k=8$ and falls into Case 2 of Lemma~\ref{lem:shorten_teeth}. For these rakes, the $2n=6$ largest balls cannot fit on the teeth, so we must select $j=0$, pairing up the 3 largest balls with the 3 smallest balls. On the left, the paired balls burn all vertices on each tooth except for its gate. The two unused balls with radii $3$ and $4$ exactly cover the $16$ spine vertices. On the right, a caterpillar is left, which can also be covered by the balls with radii $3$ and $4$, as depicted in blue.}
    \label{fig:tooth_shortening_case_2a}
\end{figure}
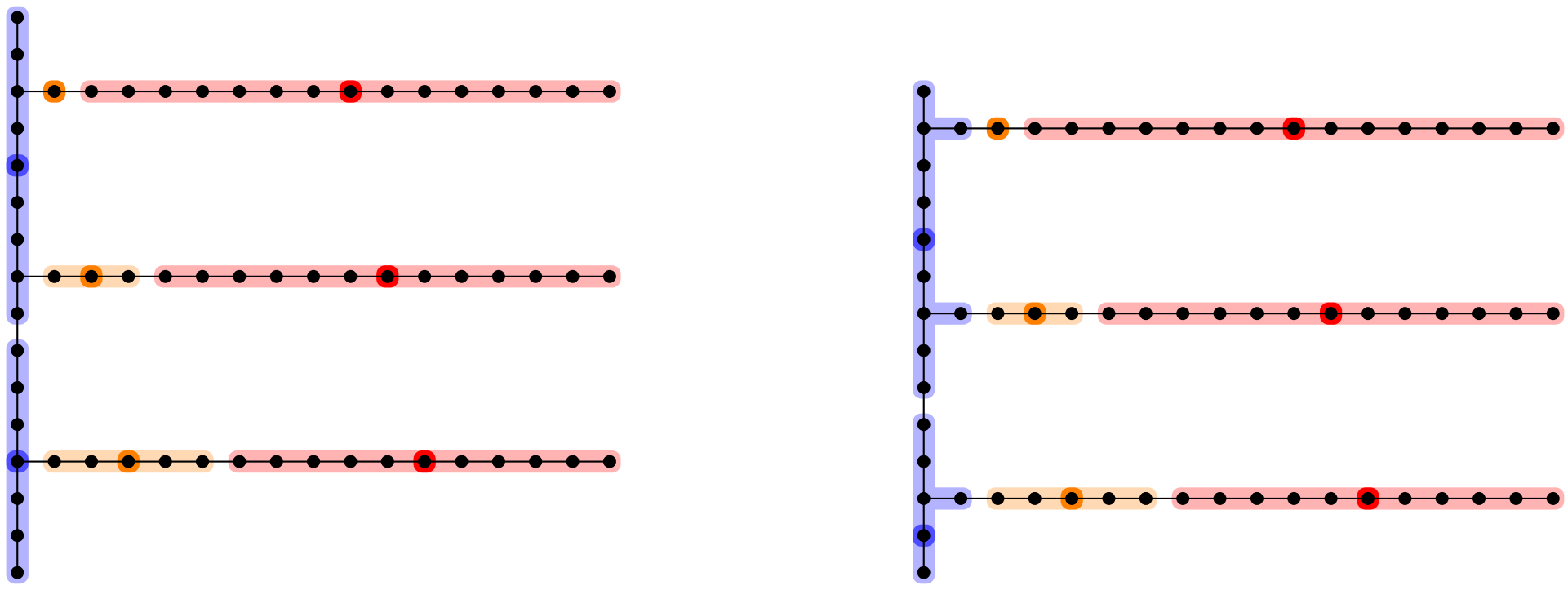
\end{proof}

\subsection{Removing a terminal portion}
\label{sec:terminal_deletion}

Our second strategy is to remove a terminal portion when an endpoint tooth and its tail together have fewer than $2k$ vertices. We define a \textit{terminal portion} to be a connected subgraph comprising at least one endpoint of the spine, some (possibly empty) subset of additional spine vertices, and all tooth vertices connecting to the spine through the gates within this subset. Every terminal portion, as well as its complement, is a rake. Therefore, covering a terminal portion either fully covers the rake or leaves a smaller rake $G'$ that satisfies the strong inductive hypothesis in the proof of~\Cref{thm:main}. 

Our proof relies on the following technical lemma, which describes a sufficient condition to ensure that a rake with 2 teeth can be covered by two balls with sufficiently-large radii.

\begin{restatable}{lemma}{twoteeth} \label{lem:two_teeth}
    Fix integers $c, e \ge 0$ with $2e \leq c$ and $m \ge 1$. Then for any $r_1 \geq r_2$ with $r_1 + r_2 \ge m + c - 1$, we can cover $R(e, c - e, c, m, 2)$ with two balls of radii $r_1$ and $r_2$.
\end{restatable}

The proof of this lemma is relegated to~\Cref{app:two_teeth}.

\terminaldeletion*

\begin{proof}
    The hypothesis gives $m + a \le 2k - 1$.
    In both cases, we begin by selecting the terminal portion $T$.
    First, let $T$ be the subtree composed of the left tail and the first tooth.
    Next, add successive spine vertices, including an entire tooth whenever its gate is added.
    Stop as soon as $T$ has at least $2k - 1$ vertices, or when all of $G$ has been selected.

    \begin{description}
        \item[Case 1: $T$ has exactly $2k - 1$ vertices] 
    \end{description}

    In this case, the largest ball covers it by~\Cref{lem:tree_center}. We cover $T$ with the $t=1$ largest ball, and delete $T$ from $G$ to obtain graph $G'$. $|G'| \leq (k - 1)^2$. Since $G'$ is either empty or a smaller rake, the strong inductive hypothesis used to prove \cref{thm:main} guarantees that $G'$ can be covered by the $k-1$ unused circles. 

    \vspace{10pt}
    We are left to consider the cases where $|T| > 2k - 1$. This means that the last spine vertex added to $T$ was a gate, since otherwise this additional spine vertex would increase $|T|$ by 1. Before this addition, $|T| \leq 2k - 2$, but after, $|T| \leq 2k + m - 2$. Note that our assumption that $m + a \leq 2k - 1$ ensures that $T$ includes at least two gates.

    \begin{description}
        \item[Case 2: $|T| > 2k - 1$, $T$ contains at least three teeth] 
    \end{description}

    The diameter of $T$ is at most $2k - 1$. A longest path contained in $T$ contains off-spine vertices from at most two teeth in $T$, one at each end. Since $T$ contains at least three teeth, at least one tooth must be omitted from this path. Since $|T| \leq 2k + m - 2$, a longest path therefore contains at most
    \begin{align*}
        (2k + m - 2) - (m - 1) = 2k - 1
    \end{align*}
    vertices. By~\Cref{lem:tree_center}, the largest ball covers $T$. \Cref{fig:terminal_deletion_case_2} depicts an overshoot at the third tooth
    and the tooth vertices omitted by a longest path. We again cover $T$ with the $t=1$ largest ball, delete $T$ from $G$ to obtain a smaller rake $G'$, and invoke the strong inductive hypothesis on $G'$ from \cref{thm:main} to cover $G'$ with the $k - 1$ unused circles. 

    \begin{figure}[tbp]
    \centering
    \begin{tikzpicture}[scale=0.6]
        \fill[red!30,rounded corners=4pt] (-0.3,-0.3) -- (4.3,-0.3) -- (4.3,3.3) -- (3.7,3.3) -- (3.7,0.3) -- (2.3,0.3) -- (2.3,3.3) -- (1.7,3.3) -- (1.7,0.3) -- (0.3,0.3) -- (0.3,3.3) -- (-0.3,3.3) -- cycle;
        \fill[red,,rounded corners=4pt] (2.7,-0.3) -- (2.7,0.3) -- (3.3,0.3) -- (3.3,-0.3) -- cycle;
        \rake{0}{0}{1}{4}{10}
    \end{tikzpicture}
    \caption{In the rake $R(0,0,1,4,10)$, which has $N = 49$, we can use the largest ball with radius $6$ to remove a terminal portion $T$ containing $3$ teeth, which has diameter $11 < 13 = 2k - 1$. $|T| = 14 > 2k - 1$, which allows us to apply the inductive hypothesis on the remaining rake, $R(1,0,1,4,7)$. Note that in this graph, we could burn a fourth additional tooth with the largest ball, but our construction shows that this is not necessary.}
    \label{fig:terminal_deletion_case_2}
\end{figure}
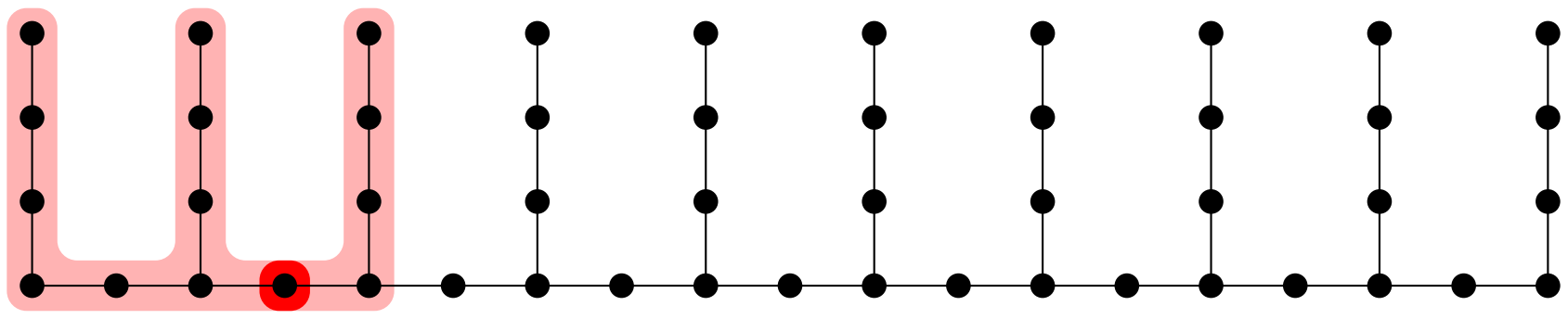

    \begin{description}
        \item[Case 3: $|T| > 2k - 1$, $T$ contains two teeth] 
    \end{description}

    In this case, we cannot guarantee that the diameter of $T$ is less than $2k - 1$. Thus, we will take a different approach, growing $T$ further and using pairs of balls to cover pairs of consecutive teeth. The following lemma describes when a rake can be covered by pairs of balls that cover pairs of consecutive teeth. 

    \begin{lemma} \label{lem:terminal_block}
    Let $m \ge 1$, $0 \le a \le c$, and $2 \le t \le k$ be integers satisfying
    \[
        m+c=2k-t.
    \]
    Then the balls with radii $k-t,k-t+1,\ldots,k-1$ cover the rake
    \[
        R = R(a, c - a, c, m, t).
    \]
\end{lemma}

\begin{proof}
    We cut $R$ into consecutive pieces containing two teeth each, with one final piece containing a single tooth if $t$ is odd. At each cut, we assign $c-a$ vertices of the spine to the piece on the left and the remaining $a$ vertices to the piece on the right. Thus, every two-tooth piece is of the form $R(a, c - a, c, m, 2)$ and has order
    \[
        2m+c+a+(c-a)=2(m+c).
    \]

    We pair the balls with radii $k-t,k-t+1,\ldots,k-1$ from opposite ends of this interval, obtaining pairs
    \[
        (k-t,k-1),\ (k-t+1,k-2),\ \ldots.
    \]
    Note that every pair has radii summing to $2k - t - 1 = m + c + 1$. By \cref{lem:two_teeth}, each pair covers one of the two-tooth pieces.

    If $t$ is even, these pairs use all $t$ balls and cover $R$. Otherwise, the middle ball with radius $r = k-\frac{t+1}{2}$ remains unpaired. The final one-tooth piece is a path of order $m+c$, and the path capacity of the remaining radius is
    \[
        2r+1 = 2k-t = m+c.
    \]
    Thus, by \cref{lem:tree_center}, this ball covers the final piece. In either case, the radii $k-t, k-t+1, \ldots, k-1$ cover $R$.
\end{proof}

    Now, we use this lemma to cover a terminal portion of $G$. Since we are in the scenario where $T$ originally contained two teeth but could not be covered by the largest ball, we observe that just before the second tooth was added to $T$, $T$ contained the left tail, the first tooth, and a full gap. Thus,
    \[
        a+m+c\le 2k-2,
        \qquad
        a+2m+c\ge 2k.
    \]
    Since $a\le c$, these inequalities imply
    \[
        k = \frac{2k}{2} \leq \frac{a + 2m + c}{2} \leq \frac{2m + 2c}{2} = m + c.
    \]
    Let $t = 2k - m - c$, so that $2 \leq 2 + a \leq t \leq k$. Consider the rake
    \[
        R = R(a, c - a, c, m, t).
    \]
    Since $m+c=2k-t$, \cref{lem:terminal_block} guarantees
    that the largest $t$ radii, $k-t,\ldots,k-1$, cover $R$.

    Place $R$ at the left end of $G$, extending the spine and
    tooth pattern if $G$ ends before $R$. Since both rakes
    have the same left tail and tooth pattern, and their right
    tails have at most $c$ vertices, one is a terminal portion
    of the other.

    If $G \subseteq R$, the chosen balls cover all of $G$.
    Otherwise, $ R \subseteq G$. Delete $R$ and let $G'$
    denote the remaining graph. By the definition of $R$,
    \begin{align*}
        |R|
        =tm+(t-1)c+a+(c-a) =t(m+c) =t(2k-t).
    \end{align*}
    Since $|G|\le k^2$, we have
    \begin{align*}
        |G'|
        =|G|-|R|\le k^2-t(2k-t) =(k-t)^2.
    \end{align*}

    If a tooth remains, deleting $R$ removes $c-a$ vertices
    from the gap before the next gate, leaving a new left tail
    of $a \leq c$ vertices. All remaining teeth and gaps are
    unchanged, so $G'$ is a smaller rake. If $G'$ is nonempty,
    its positive order implies $t<k$.
    
    Therefore, the largest $t$ radii either cover all of $G$
    or leave a smaller nonempty rake $G'$ satisfying
    $|G'|\le (k-t)^2$, meaning that \cref{thm:main} guarantees that $G'$ can be covered by the remaining unused circles.
\end{proof}

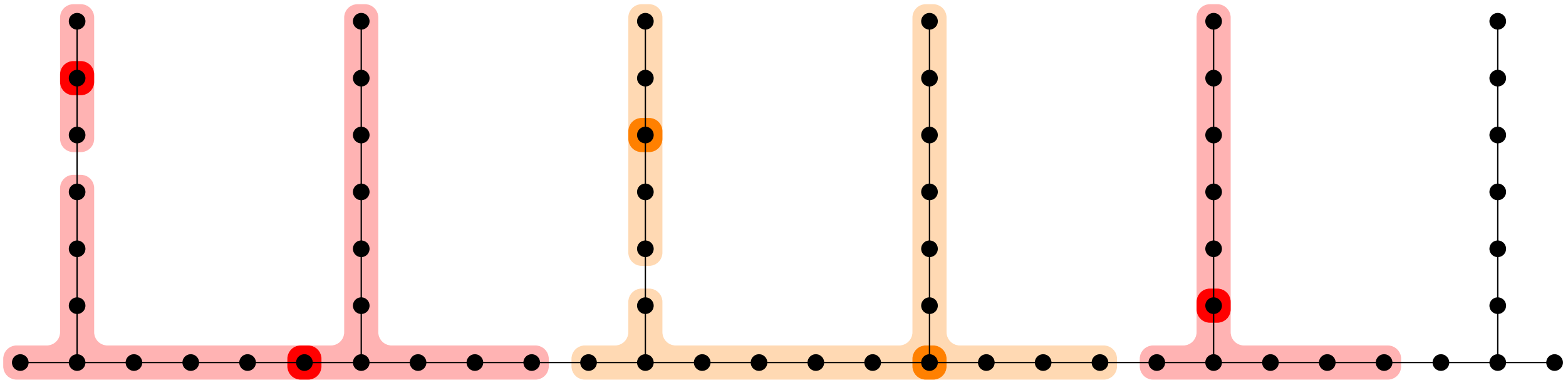
\begin{figure}[tbp]
    \centering
    \begin{tikzpicture}[scale=0.6]
        \fill[red!30,rounded corners=4pt] (-1.3,-0.3) -- (8.3,-0.3) -- (8.3,0.3) -- (5.3,0.3) -- (5.3,6.3) -- (4.7,6.3) -- (4.7,0.3) -- (0.3,0.3) -- (0.3,3.3) -- (-0.3,3.3) -- (-0.3,0.3) -- (-1.3,0.3) -- cycle;
        \fill[red,rounded corners=4pt] (3.7,-0.3) -- (3.7,0.3) -- (4.3,0.3) -- (4.3,-0.3) -- cycle;

        \fill[red!30,rounded corners=4pt] (-0.3,3.7) -- (0.3,3.7) -- (0.3,6.3) -- (-0.3,6.3) -- cycle;
        \fill[red,rounded corners=4pt] (-0.3,4.7) -- (0.3,4.7) -- (0.3,5.3) -- (-0.3,5.3) -- cycle;

        \fill[orange!30, rounded corners=4pt] (8.7,-0.3) -- (18.3,-0.3) -- (18.3,0.3) -- (15.3,0.3) -- (15.3,6.3) -- (14.7,6.3) -- (14.7,0.3) -- (10.3,0.3) -- (10.3,1.3) -- (9.7,1.3) -- (9.7,0.3) -- (8.7,0.3) -- cycle;
        \fill[orange,rounded corners=4pt] (14.7,-0.3) -- (14.7,0.3) -- (15.3,0.3) -- (15.3,-0.3) -- cycle;

        \fill[orange!30,rounded corners=4pt] (9.7,1.7) -- (10.3,1.7) -- (10.3,6.3) -- (9.7,6.3) -- cycle;
        \fill[orange,rounded corners=4pt] (9.7,3.7) -- (10.3,3.7) -- (10.3,4.3) -- (9.7,4.3) -- cycle;

        \fill[red!30,rounded corners=4pt] (18.7,-0.3) -- (23.3,-0.3) -- (23.3,0.3) -- (20.3,0.3) -- (20.3,6.3) -- (19.7,6.3) -- (19.7,0.3) -- (18.7,0.3) -- cycle;

        \fill[red,rounded corners=4pt] (19.7,0.7) -- (20.3,0.7) -- (20.3,1.3) -- (19.7,1.3) -- cycle;
        
        \rake{1}{1}{4}{7}{6}
    \end{tikzpicture}
    \caption{The rake $R(1,1,4,7,6)$ falls into Case 3 of \Cref{lem:terminal_deletion}. This graph has $N = 64$, so $k = 8$. Note that $m = 6 \leq 15 = 2k - a$. We pair up the balls with radii $3,7$ and with radii $4,6$ and use the ball with radius $5$ to cover the first 5 teeth (shown in red and orange). The remaining graph is the rake $R(1,1,4,7,1)$, which can easily be covered with balls of radii $0$, $1$, and $2$.}
    \label{fig:terminal_deletion_case_3}
\end{figure}
    \section{Two balls per tooth}\label{sec:paired_teeth}

In this section, we prove~\Cref{lem:paired}.

\pairedcover*

We begin by giving an informal overview of the construction used in the proof.
Since $c \ge a$, $b \ge 0$, and $m + a \ge 2k$, we have
\[
    k^2 \ge N = nm + (n - 1)c + a + b \ge n(m + a) \ge 2kn.
\]
Thus $k \ge 2n$.
Reserve the largest $2n$ radii for the teeth, leaving all smaller radii for the spine.
Letting $K = k - 2n$, the largest $2n$ radii run from $K$ to $k - 1$.
We pair the smallest reserved radius with the largest, and continue inward in the
same fashion to form the set of pairs
\[
    (K, k - 1),\ (K + 1, k - 2),\ \dotsc,\ (k - n - 1, k - n).
\]
Every pair has the same total sum of path capacities,
and each tooth has the same number of vertices.
Subtracting the tooth length from a pair's total path capacity leaves the same capacity for the spine for every pair.
Let $D$ be the constant capacity remaining for the spine for every pair.
We can see that for any chosen interval on the spine
of at most $D$ vertices that contains the tooth's gate,
the pair's two balls can be positioned to cover both the entire tooth and the chosen spine interval.

Using the above observation, we now reduce the task to covering the spine with
the following two types of intervals:
\begin{enumerate}[label=\arabic*., leftmargin=*]
    \item The $n$ pairs result in one spine interval per tooth.
    Each such interval contains at most $D$ vertices and must contain the gate of its assigned tooth.
    \item The $K$ unpaired balls may cover additional spine intervals,
    with at most $1, 3, \dotsc, 2K - 1$ vertices, respectively.
    Each unpaired ball is used at most once, and its interval is not restricted to contain a gate.
\end{enumerate}
The intervals may overlap, but together they must cover every spine vertex.
Once we have placed them, each pair covers its chosen interval and its entire tooth,
so the resulting balls cover the whole rake.

Note that the first type of interval has total capacity $nD$, and the second has total capacity $K^2$.
From the bound $N \le k^2$ we can see that the sum $nD + K^2$ is at least the number of spine vertices,
implying that we have enough total capacity to cover the spine.
The remaining difficulty is ensuring that every pair's interval contains its gate.

We process the teeth from left to right, trying to place their intervals consecutively along the spine.
For the current tooth, we try an interval containing $D$ vertices starting at the first uncovered vertex.
If it contains the gate, we assign it to the tooth's pair and proceed to the next tooth.
If it stops before the gate, we insert an interval from an unused unpaired ball at the same starting vertex,
using its full capacity, and try again for the same tooth.
We will check that every unpaired interval has capacity at most $D$,
so an insertion of an unpaired interval also ends before the gate.

As long as we continue in this way and the spine is not yet covered,
each placed interval uses its full capacity on new vertices.
The unused capacity therefore remains at least the number of uncovered vertices.
Once every pair has its interval, the unused intervals have no gate requirement,
so we can append them consecutively to finish the cover.

A gate may instead already be covered when its tooth's turn arrives.
Then the preceding pair's interval has reached two consecutive gates and all $c$ vertices between them.
Since every gap has the same number of vertices,
an interval of the same capacity starting at any remaining gate reaches the next gate.
We can therefore finish by starting each remaining pair's interval at its own gate.
The last interval also covers the right tail, which has at most $c$ vertices.

The only possible failure is to need an unpaired interval after all have been used.
In this case, there are at least $D$ uncovered vertices before the current gate
since the paired interval with $D$ vertices does not reach the current gate.
The $D$ vertices of the attempted interval lie entirely in the preceding gap or the left tail,
each of which has at most $c$ vertices.
Thus $c \ge D$, so every later gap also contains at least $D$ vertices.
The attempted interval and these later gaps therefore give at least $D$ uncovered vertices before each remaining gate.
These disjoint portions already require all the unused capacity: one interval of capacity $D$ per remaining gate.
The gates themselves are additional uncovered vertices.
This contradicts the fact that the unused capacity is at least the number of uncovered vertices.

\subsection{From teeth to spine intervals}

We now formalize the above argument to prove \Cref{lem:paired}.
Let $K = k - 2n$
and pair the largest $2n$ radii by matching the smallest with the largest and continuing inward:
\[
    (K, k - 1),\ \dotsc,\ (k - n - 1, k - n).
\]
Each pair has radius sum $k + K - 1 = 2(k - n) - 1$,
so its two path capacities add to $4(k - n)$.
After allowing for the $m - 1$ vertices of a tooth outside the spine, the remaining capacity is
\[
    D = 4(k - n) - (m - 1).
\]
Since every pair has the same capacity $D$ for the spine, we arbitrarily assign one pair to each tooth.
We keep this assignment fixed:
each pair will cover its assigned tooth together with a spine interval containing that tooth's gate.
We now show that this capacity can cover any spine interval containing the gate,
regardless of how its vertices are divided between the two sides of the gate.

\begin{lemma}
    \label{lem:paired_local_cover}
    Each pair of radii can cover its assigned tooth together with any spine interval
    that contains its gate and has at most $D$ vertices.
\end{lemma}
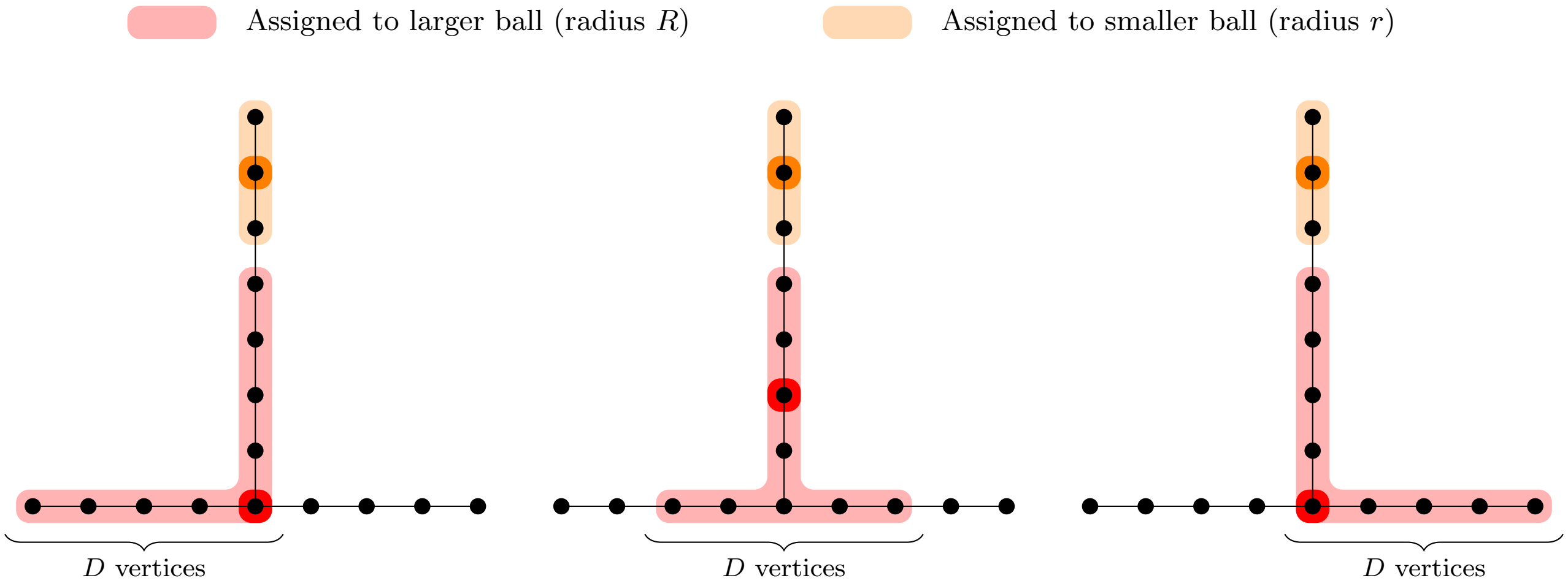
\begin{figure}[!b]
    \centering
    \begin{tikzpicture}[scale=0.6]
        \fill[red!30,rounded corners=4pt] (-2.3,8.4) rectangle (-0.7,9);
        \node[anchor=west,font=\footnotesize] at (-0.4,8.7)
            {Assigned to larger ball (radius $R$)};
        \fill[orange!30,rounded corners=4pt] (10.2,8.4) rectangle (11.8,9);
        \node[anchor=west,font=\footnotesize] at (12.1,8.7)
            {Assigned to smaller ball (radius $r$)};

        \foreach \offset/\leftend/\rightend/\centerheight in {0/-4/0/0,9.5/-2/2/2,19/0/4/0} {
            \begin{scope}[shift={(\offset,0)}]
                \fill[red!30,rounded corners=4pt]
                    (\leftend-0.3,-0.3) -- (\rightend+0.3,-0.3) --
                    (\rightend+0.3,0.3) -- (0.3,0.3) -- (0.3,4.3) --
                    (-0.3,4.3) -- (-0.3,0.3) -- (\leftend-0.3,0.3) -- cycle;
                \fill[red,rounded corners=4pt]
                    (-0.3,\centerheight-0.3) rectangle (0.3,\centerheight+0.3);
                \fill[orange!30,rounded corners=4pt]
                    (-0.3,4.7) rectangle (0.3,7.3);
                \fill[orange,rounded corners=4pt]
                    (-0.3,5.7) rectangle (0.3,6.3);

                \rake{4}{4}{4}{8}{1}

                \draw[decorate,decoration={brace,mirror,amplitude=5pt}]
                    (\leftend-0.5,-0.5) -- (\rightend+0.5,-0.5);
                \node at ({(\leftend+\rightend)/2},-1.1) {\scriptsize $D$ vertices};
            \end{scope}
        }
    \end{tikzpicture}
    \caption{
        Three possible coverings of a tooth and a spine interval, using radii $r = 1$ and $R = 4$.
        For each of these spine intervals with $D$ vertices,
        the red subtree contains the same remaining tooth vertices and $D$ spine vertices.
        Its $2R + 1$ vertices can therefore be covered by the larger ball
        regardless of how the spine interval lies around the gate.
    }
    \label{fig:paired_local}
\end{figure}
\begin{proof}
    Fix a pair and let its radii be $r$ and $R$ with $r < R$.
    The smaller radius is at most $k - n - 1$.
    Since~\Cref{lem:paired} assumes $2(k - n) \le m$, we have
    \[
        2r + 1 \le 2(k - n) - 1 \le m - 1.
    \]
    Thus the tooth has at least $2r + 1$ vertices outside the spine.
    Place the smaller ball so that it covers exactly the $2r + 1$ tooth vertices that are farthest from the gate.
    The remaining part of the tooth consists of $(m - 1) - (2r + 1)$ vertices outside the spine and the gate.

    Now choose any spine interval that contains the gate and has at most $D$ vertices.
    The remaining part of the tooth and the chosen spine interval form a subtree containing at most
    \[
        (m - 1) - (2r + 1) + D = 4(k - n) - (2r + 1) = 2R + 1
    \]
    vertices.
    By~\Cref{lem:tree_center}, the larger ball can cover this subtree.
\end{proof}

The construction used in \Cref{lem:paired_local_cover} is illustrated in \Cref{fig:paired_local}.

\subsection{Placing the intervals on the spine}

We now set the teeth aside and focus only on covering the spine with two types of intervals.
For each gate, we have one interval that must contain that gate and can contain at most $D$ vertices.
In total, there are $n$ such intervals.
By \Cref{lem:paired_local_cover}, this type of interval
corresponds to the spine intervals that can be covered by a pair of radii.

    \begin{algorithm}[!b]
        \small
        \caption{Placing intervals assigned to gates and intervals from unpaired balls}
        \label{alg:paired_spine}
        \SetKwInput{Input}{Input}

        \Input{A path with vertices $0, \dotsc, P - 1$, gates $g_0, \dotsc, g_{n - 1}$,
            and interval capacities satisfying~\Cref{lem:paired_spine}}
        $x = 0$ and $i = 0$ \\
        Fix an arbitrary order for the unpaired radii $0, \dotsc, K - 1$ \\
        \While{$i < n$}{
            \uIf{$x \le g_i \le x + D - 1$}{
                Assign $[x, \min\{x + D - 1, P - 1\}]$ to $g_i$ \\
                \If{$x + D \ge P$}{
                    Assign $\{g_j\}$ to every remaining gate $g_j$ \\
                    \textbf{return}
                }
                $x = x + D$ and $i = i + 1$ \\
            }
            \uElseIf{$x + D - 1 < g_i$}{
                Take the next unused unpaired radius $r$ \\
                Place its interval at $[x, x + 2r]$ \\
                $x = x + 2r + 1$ \tcp{Retry the same gate}
            }
            \Else{
                \ForEach{remaining gate $g_j$}{
                    Assign $[g_j, \min\{g_j + D - 1, P - 1\}]$ to $g_j$ \\
                }
                \textbf{return}
            }
        }
        Cover any remaining path vertices by appending unused unpaired intervals,
        shortening the last interval if necessary \\
    \end{algorithm}

The $K$ unpaired balls can then cover additional intervals of at most $1, 3, \dotsc, 2K - 1$ vertices, respectively.
These intervals can be placed anywhere on the spine, without needing to contain a gate.
The intervals may overlap, and each unpaired ball is used at most once.

We now show how to place these intervals when $2K - 1 \le D$,
so that no unpaired interval has a larger size limit than an interval assigned to a gate.
We also assume that their total capacity $nD + K^2$ is at least the number of spine vertices.
In the next subsection, we show that both inequalities hold for the rake.

\begin{lemma}
    \label{lem:paired_spine}
    Let a path have $P$ vertices and gates $g_0$, $g_1$, $\dotsc$, $g_{n - 1}$ in this order,
    with $c$ vertices strictly between consecutive gates.
    Suppose there are $a$ vertices before the first gate and $b$ after the last, where $0 \le a \le b \le c$.
    Let integers $D \ge 1$ and $K \ge 0$ satisfy
    \[
        2K - 1 \le D
        \qquad\text{and}\qquad
        P \le nD + K^2.
    \]
    Then the path can be covered by one interval containing $g_i$ and at most $D$ vertices for each gate $g_i$,
    together with at most one interval containing at most $2r + 1$ vertices for each $0 \le r < K$.
\end{lemma}
\begin{proof}
    Number the path vertices from $0$ to $P - 1$.
    We place the intervals from left to right using~\Cref{alg:paired_spine}.
    At any time in the execution of the algorithm,
    $x$ represents the coordinate of the first uncovered vertex.
    By induction, all vertices before $x$ have been covered.

    We now prove that~\Cref{alg:paired_spine} covers the path while satisfying the restrictions in the lemma statement.
    At each step, consider the first gate $g_i$ whose assigned interval has not yet been placed.
    When $x + D - 1 < g_i$, the interval from an unpaired ball contains at most $D$ vertices
    by the assumption $2K - 1 \le D$, so it also ends before the gate.
    Advancing $x$ by its number of vertices therefore leaves $x \le g_i$.
    Below we show that an unused interval is always available when this branch occurs.

    \Cref{fig:paired_greedy} shows an example where two successive insertions
    are needed before the interval $[x, x + D - 1]$ contains the gate.

    \begin{figure}[!b]
    \centering
    \begin{tikzpicture}[scale=0.6]
        \node[font=\footnotesize,anchor=east] at (-1.5,7) {Before insertion};
        \node[font=\footnotesize,anchor=east] at (-1.5,3.5) {After first insertion};
        \node[font=\footnotesize,anchor=east] at (-1.5,0) {After second insertion};
        \foreach \yy in {3.5,0} {
            \fill[orange!30,rounded corners=4pt] (-0.3,\yy-0.3) rectangle (2.3,\yy+0.3);
            \fill[orange,rounded corners=4pt] (0.7,\yy-0.3) rectangle (1.3,\yy+0.3);
        }
        \fill[orange!30,rounded corners=4pt] (2.7,-0.3) rectangle (7.3,0.3);
        \fill[orange,rounded corners=4pt] (4.7,-0.3) rectangle (5.3,0.3);
        \foreach \yy/\start in {7/0,3.5/3,0/8} {
            \fill[red!30,rounded corners=4pt]
                (\start-0.3,\yy-0.3) rectangle (\start+6.3,\yy+0.3);
            \draw (0,\yy) -- (15,\yy);
            \foreach \j in {0,...,15} {
                \node[v] at (\j,\yy) {};
            }
            \node[font=\footnotesize,below=6pt] at (12,\yy) {$g_i$};
            \node[font=\footnotesize,below=6pt] at (\start,\yy) {$x$};
            \draw[decorate,decoration={brace,amplitude=5pt}]
                (\start-0.5,\yy+0.6) -- (\start+6.5,\yy+0.6)
                node[midway,above=5pt] {\scriptsize $D$ vertices};
        }
    \end{tikzpicture}
    \caption{
        Two successive insertions of intervals from unpaired balls.
        Red marks the interval $[x, x + D - 1]$ being tried, and orange marks the intervals already inserted.
        The red interval contains $g_i$ only after the second insertion.
f    }
    \label{fig:paired_greedy}
\end{figure}
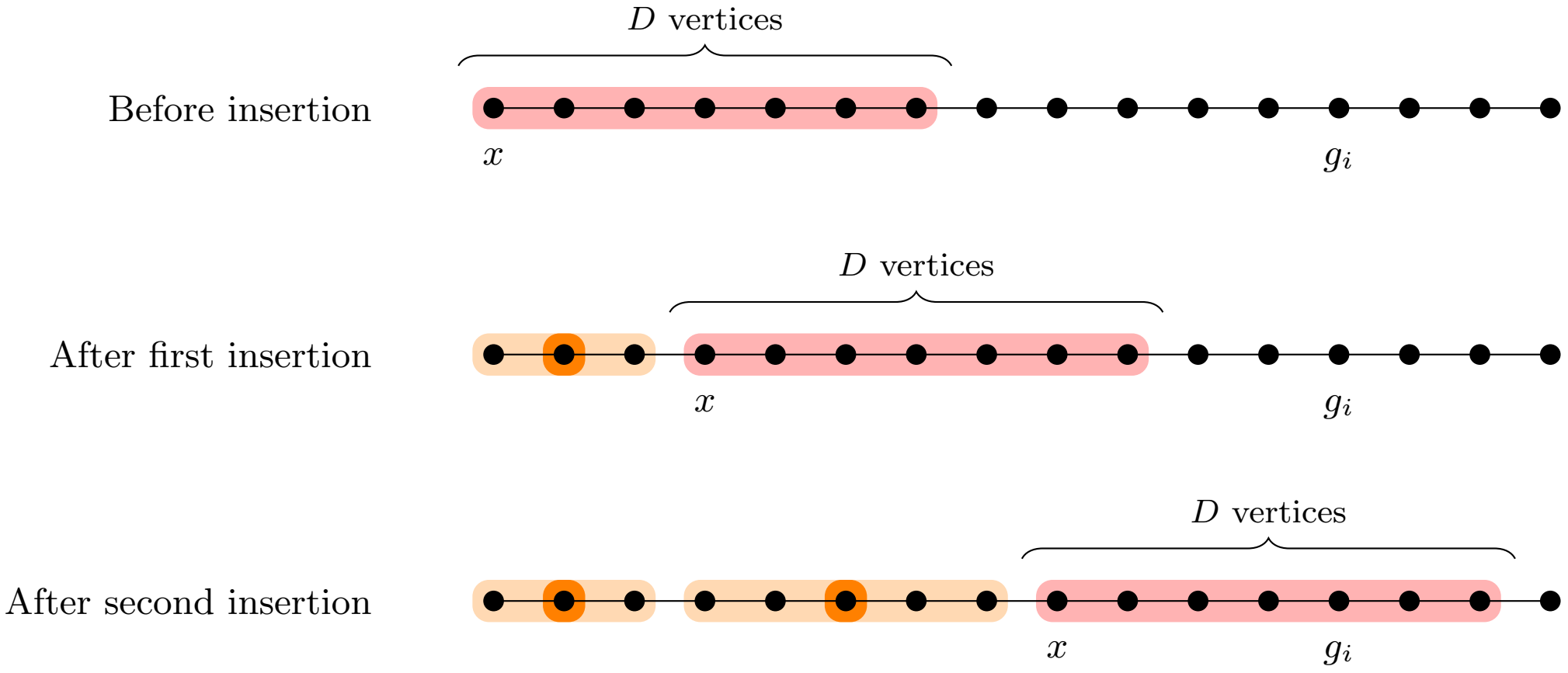

    If $g_i < x$, the interval assigned to the preceding gate $g_{i - 1}$ must have covered $g_i$.
    To see this, initially $x = 0 \le g_0$, and the second branch never advances $x$ past the current gate.
    Thus $g_i < x$ can occur only immediately after placing the interval assigned to $g_{i - 1}$.
    That interval contains $g_{i - 1}$ and ends at $x - 1 \ge g_i$, so it contains both gates.
    Counting both gates and the $c$ vertices between them gives $D \ge c + 2$.

    Every gap has $c$ vertices, so an interval of capacity $D$ can cover any two consecutive gates
    and all vertices between them.
    The intervals assigned to the remaining gates cover every vertex from $g_i$ through the last gate,
    and $b \le c$ ensures that they also cover the right tail.
    Since $g_i < x$, every vertex before $g_i$ is already covered.
    This finishes the cover.
    \Cref{fig:paired_greedy_checks} shows an example of this placement.

    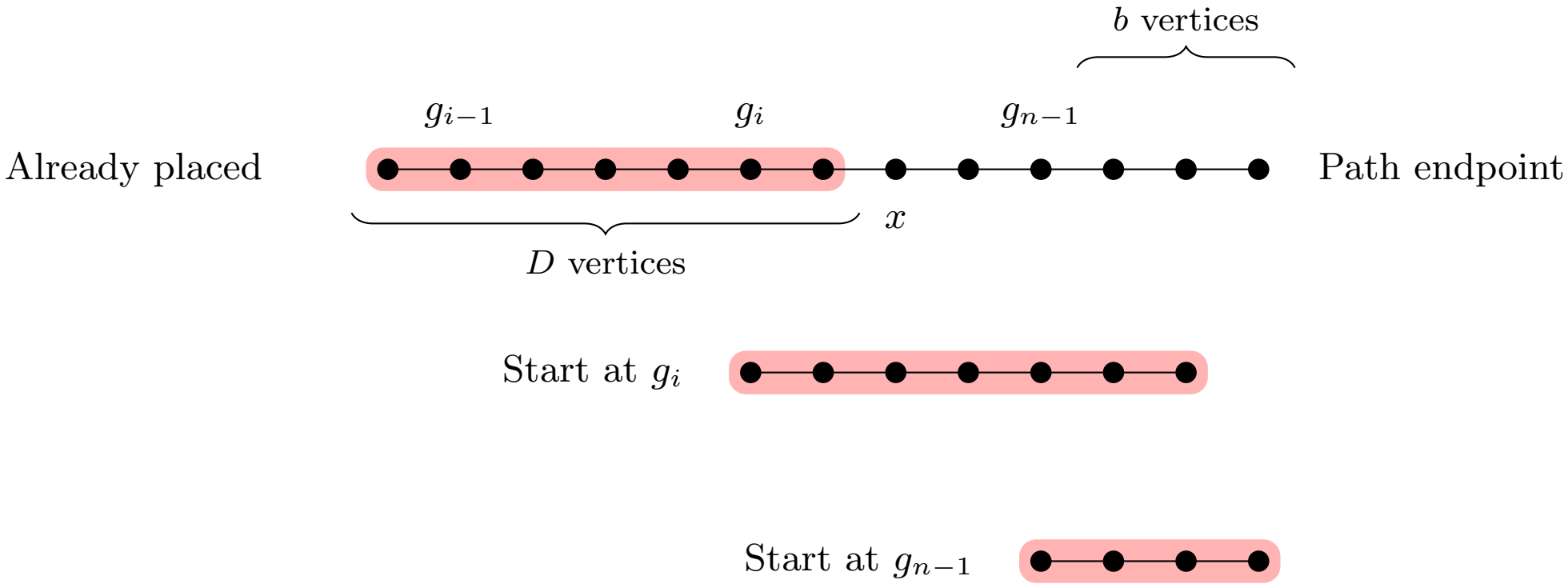
\begin{figure}[!tb]
    \centering
    \begin{tikzpicture}[scale=0.6]
        \node[font=\footnotesize,anchor=east] at (-2.5,4) {Already placed};
        \fill[red!30,rounded corners=4pt] (-1.3,3.7) rectangle (5.3,4.3);
        \fill[red!30,rounded corners=4pt] (3.7,0.9) rectangle (10.3,1.5);
        \fill[red!30,rounded corners=4pt] (7.7,-1.7) rectangle (11.3,-1.1);
        \draw (-1,4) -- (11,4);
        \draw (4,1.2) -- (10,1.2);
        \draw (8,-1.4) -- (11,-1.4);
        \foreach \j in {-1,...,11} {
            \node[v] at (\j,4) {};
        }
        \foreach \j in {4,...,10} {
            \node[v] at (\j,1.2) {};
        }
        \foreach \j in {8,...,11} {
            \node[v] at (\j,-1.4) {};
        }
        \foreach \j/\lab in {0/g_{i - 1},4/g_i,8/g_{n - 1}} {
            \node[font=\footnotesize,above=6pt] at (\j,4) {$\lab$};
        }
        \node[font=\footnotesize,below=6pt] at (6,4) {$x$};
        \node[font=\footnotesize,anchor=east] at (3.3,1.2) {Start at $g_i$};
        \node[font=\footnotesize,anchor=east] at (7.3,-1.4) {Start at $g_{n - 1}$};
        \node[font=\footnotesize,anchor=west] at (11.6,4) {Path endpoint};
        \draw[decorate,decoration={brace,mirror,amplitude=5pt}] (-1.5,3.4) -- (5.5,3.4)
            node[midway,below=5pt] {\scriptsize $D$ vertices};
        \draw[decorate,decoration={brace,amplitude=5pt}] (8.5,5.4) -- (11.5,5.4)
            node[midway,above=5pt] {\scriptsize $b$ vertices};
    \end{tikzpicture}
    \caption{
    The interval already placed on the spine contains $g_{i - 1}$ and $g_i$.
    Below it are the intervals assigned to the remaining gates, each starting at its own gate.
    This fully covers the rake.
    }
    \label{fig:paired_greedy_checks}
\end{figure}

    We may therefore assume that only the first two branches occur.
    Until the path is covered, each interval placed in these branches starts at the first uncovered vertex,
    so the intervals are consecutive and do not overlap.
    If part of the path remains uncovered,
    every interval already placed has covered exactly as many new vertices as its capacity.
    Since $nD + K^2 \ge P$, the unused intervals therefore have total capacity
    at least the number of uncovered vertices.
    Once every gate has received its interval,
    any unused intervals come from unpaired balls that are not required to contain a gate.
    If any vertices remain uncovered, we can therefore cover them in the final step.

    The only possible failure is in the second branch at some gate $g_i$,
    where the attempted interval ends before $g_i$, but no interval from an unpaired ball remains.

    Note that in this case, the attempted interval contains $D$ uncovered vertices before $g_i$,
    and every later gap between adjacent gates contains at least $D$ vertices as well.
    Indeed, if $i > 0$, the preceding gate $g_{i - 1}$ lies before $x$ because its interval has already been placed.
    All $D$ vertices of the attempted interval then lie among the $c$ vertices between these gates, so $c \ge D$.
    If $i = 0$, the attempted interval lies in the left tail instead, giving $D \le a \le c$.

    The attempted interval and the gaps before later gates are disjoint and still uncovered.
    Together, they contain at least $(n - i)D$ vertices: at least $D$ before each of the $n - i$ remaining gates.
    The remaining gates themselves are additional uncovered vertices,
    so there are strictly more than $(n - i)D$ uncovered vertices.
    However, the only unused intervals are those assigned to these gates, with total capacity $(n - i)D$.
    This contradicts the fact that the unused capacity is at least the number of uncovered vertices.

    Thus the second branch cannot fail, and the algorithm produces the required cover.
\end{proof}

\subsection[Completing the cover]{Completing the cover}

\begin{proof}[Proof of~\Cref{lem:paired}]
    We now combine the two preceding lemmas to cover the rake.
    \Cref{lem:paired_spine} will place intervals covering the spine,
    and~\Cref{lem:paired_local_cover} will let each pair cover its tooth together with its assigned interval.

    We first check the hypotheses of~\Cref{lem:paired_spine}.
    By the definition of a rake, there are exactly $c$ vertices strictly between consecutive gates,
    at most $c$ vertices before the first gate, and at most $c$ vertices after the last.

    Let $P$ be the number of spine vertices; we now show that $P \le nD + K^2$.
    The $n$ teeth contain $n(m - 1)$ vertices outside the spine
    and the balls have total path capacity $k^2$.
    Each pair of balls has total path capacity $D + (m - 1)$, and the unpaired balls have total path capacity $K^2$.
    Thus $k^2 = n(D + (m - 1)) + K^2$.
    Since $N \le k^2$, subtracting $n(m - 1)$ from both sides gives
    \[
        P = N - n(m - 1) \le k^2 - n(m - 1) = nD + K^2.
    \]

    We also need $D \ge 1$ and $2K - 1 \le D$.
    Both follow from the assumption $m \le 2k$:
    \[
        D = 4(k - n) - (m - 1) \ge 4(k - n) - (2k - 1) = 2K + 1.
    \]

    We can now apply~\Cref{lem:paired_spine} to choose intervals covering the spine.
    Place each pair to cover its assigned tooth and its chosen interval,
    as guaranteed by~\Cref{lem:paired_local_cover}.
    For each interval from an unpaired ball, place that ball at a middle vertex of the interval.
    These balls cover the spine and all the teeth, using each available radius at most once.
\end{proof}

    \section{One ball per tooth}\label{sec:one_ball_teeth}

\oneballcover*

We prove~\Cref{lem:one_ball} by first taking the $n$ balls with largest radii, and assigning each one to a distinct tooth.
Each ball covers the corresponding tooth and an interval of the spine, so that the number of vertices covered exceeds the ball's diameter. After this assignment, we are left with at most $n + 1$ uncovered spine intervals. 

If $m \geq 2n$, we use~\Cref{lem:path_forest} to cover the remainder of the spine. Otherwise, we cover the spine with two types of intervals, in a manner similar to~\Cref{sec:paired_teeth}.

\subsection{Covering a tooth and a spine interval}

Let $p = k - n$ be the number of balls left after assigning one ball per tooth. Since $2n \leq m \leq 2k - 2n$, $2n \leq k$. This inequality combined with the hypothesis $m \le 2(k - n)$ from~\Cref{lem:one_ball} give $p \ge n$ and $m \le 2p$. Thus, the balls with radius $p$, $p + 1$, $\dotsc$, $p + n - 1$ will each fully cover a tooth and leave sufficient balls remaining to cover the rest of the graph. We now describe how each ball covers a tooth; \Cref{sec:subtree_disjoint} verifies that these covers fit in the rake without overlap.

Consider the ball with radius $r = p + j$, where $0 \le j < n$, assigned to some tooth $t$ in $G$. We claim that this ball covers the subtree formed by taking $t$, $t$'s gate, $2j + 1$ spine vertices to the right of the gate, and $L_j$ vertices to the left of the gate, where
\[
    L_j = 2r - \max\{m - 1, 2j + 1\}.
\]

The path between the tooth tip and the right endpoint has at most $2r$ edges, because 
\[
    m + 2j \le 2p + 2j = 2r.
\]

Similarly, the path between the tooth tip and the left endpoint has at most $2r$ edges because 
\[
    m - 1 + L_j \le 2r - (m - 1) + m - 1 = 2r.
\]

Finally, the path between the left and right endpoints also has at most $2r$ edges since 
\[
    2j + 1 + L_j \le 2r - (2j + 1)+ 2j + 1 = 2r.
\]

Thus, every path between two of the three endpoints of the subtree has at most $2r$ edges, meaning that the subtree has diameter at most $2r$. Hence,~\Cref{lem:tree_center} guarantees that the radius-$r$ ball will successfully cover it.

\begin{figure}[tbp]
    \centering
    \begin{tikzpicture}[scale=0.6]
        \begin{scope}
            \node[font=\small] at (-1,6.5) {(a) The tooth is the longer arm};
            \fill[red!30,rounded corners=4pt]
                (-3.3,-0.3) -- (0.3,-0.3) -- (0.3,5.3) -- (-0.3,5.3) --
                (-0.3,0.3) -- (-3.3,0.3) -- cycle;
            \fill[orange!30,rounded corners=4pt] (0.7,-0.3) rectangle (3.3,0.3);
            \fill[red,rounded corners=4pt] (-0.3,0.7) rectangle (0.3,1.3);
            \rake{6}{4}{6}{6}{1}

            \node[left=4pt,font=\footnotesize] at (0,2.8) {$m - 1$};
            \node[below=6pt,font=\footnotesize] at (-1.5,0) {$L_j$};
            \node[below=6pt,font=\footnotesize] at (2,0) {$2j + 1$};
            \node[font=\footnotesize] at (-3.6,4.2) {diameter: $2r$ edges};
            \node[font=\footnotesize] at (1,-1.7) {$2j + 1$ extra vertices};
        \end{scope}
        \begin{scope}[shift={(14,0)}]
            \node[font=\small] at (-1,6.5) {(b) The right arm is longer};
            \fill[red!30,rounded corners=4pt] (-5.3,-0.3) rectangle (3.3,0.3);
            \fill[orange!30,rounded corners=4pt] (-0.3,0.7) rectangle (0.3,2.3);
            \fill[red,rounded corners=4pt] (-1.3,-0.3) rectangle (-0.7,0.3);
            \rake{6}{4}{6}{3}{1}

            \node[right=5pt,font=\footnotesize] at (0,1.5) {$m - 1$ extra vertices};
            \node[below=6pt,font=\footnotesize] at (-2.5,0) {$L_j$};
            \node[below=6pt,font=\footnotesize] at (2,0) {$2j + 1$};
            \node[font=\footnotesize] at (-1,-1.7) {diameter: $2r$ edges};
        \end{scope}
    \end{tikzpicture}
    \caption{
    Two possible longest paths in the subtree assigned to radius $r = p + j$.
    The red path has $2r$ edges and therefore $2r + 1$ vertices.
    The orange vertices lie outside it: there are $2j + 1$ in (a) and $m - 1$ in (b).
    The gate is already on the red path, so the additional contribution is $\min\{m - 1, 2j + 1\}$.
    The drawings are schematic.}
    \label{fig:single_local}
\end{figure}
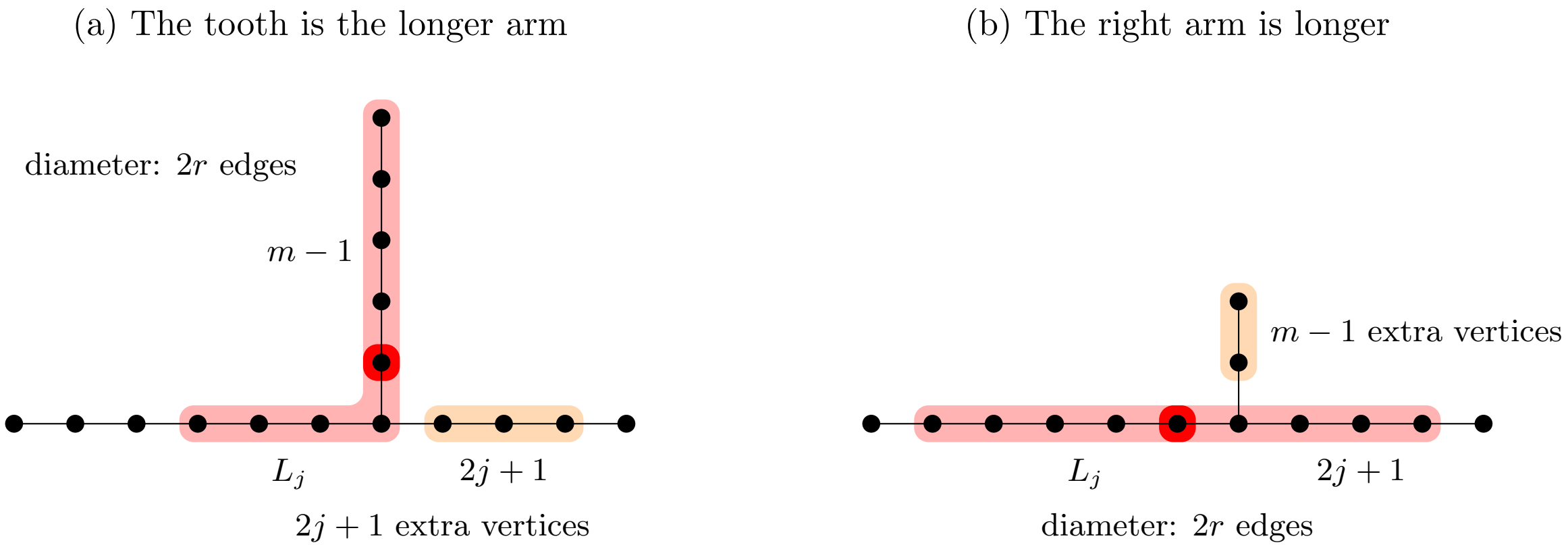

The longest path in the subtree contains the gate and $2r$ other vertices.
If $L_j = 2r - m + 1$, the $2j + 1$ vertices to the right of the gate lie outside that path.
Otherwise, the $m - 1$ tooth vertices lie outside it.
Thus, the subtree contains a longest path of size $2r + 1$ and $\min\{m - 1, 2j + 1\}$ additional vertices.
\Cref{fig:single_local} shows these two possibilities.

The use of additional covered vertices has a precedent in~\cite{CMO25}, where branching within a rooted subtree
can cover vertices beyond those on its longest root-to-leaf path.

\subsection{Keeping the chosen subtrees disjoint}
\label{sec:subtree_disjoint}

We now assign the balls to the teeth to produce a partial covering of subtrees. To add the vertex counts of each subtree, their chosen spine intervals must not overlap.
A long interval to the right of one gate should therefore face a short interval to the left of the next gate.
We index the balls with radius $p$, $p + 1$, $\dotsc$, $p + n - 1$ by assigning index $i$ to the ball with radius $p + i$. Then, we assign the largest unused index to the first gate, the smallest unused index to the next,
and continue alternating until every gate has an index.
The order is
\[
    n - 1, 0, n - 2, 1, \dotsc,
\]
and every two consecutive indices have sum at most $n - 1$.

Suppose consecutive gates are assigned indices $i$ and $j$, in that order. The first spine interval covers $2i + 1$ of the vertices between the gates from the left,
and the second covers $L_j$ of them from the right.
The definition of $L_j$ gives $L_j \le 2(p + j) - (m - 1)$.
Their combined coverage is therefore at most
\[
    (2i + 1) + L_j \le
    2p - m + 2(i + j) + 2 < 2p - m + 2n
    \le 2k - m.
\]

Since $m + a \ge 2k$, the gap contains at least this many vertices. Thus, the two adjacent subtrees do not intersect.

We also check that the chosen spine intervals are contained within the spine.
The left side of each spine interval has length at most $2(k - 1) - (m - 1) = 2k - m - 1$.
The right side has length at most $2n - 1$, which is at most $2k - m - 1$ because $m \le 2p$.
The hypotheses $m + a, m + b \ge 2k$ give $a, b \ge 2k - m$. Therefore, there are enough spine vertices beyond the first and last gates for all the chosen intervals.

With this assignment of balls to teeth, the chosen tooth subtrees are disjoint. The diameters of the used balls sum to $k^2 - p^2$. Their chosen subtrees cover this many vertices, together with the additional $\min\{m - 1, 2j + 1\}$ vertices for each index.
Since $N \le k^2$, the number of vertices still uncovered is at most $p^2$ minus the total number of additional vertices. We note that all remaining uncovered vertices lie on the spine.
Next, we take advantage of the additional vertices covered by each ball to finish covering the spine in two different ways.

\subsection{Covering the remaining spine}

\begin{proof}[Proof of~\Cref{lem:one_ball}]
    After using the disjoint tooth covers, we are left to cover the remaining spine vertices with the balls of radius $0, 1, \dotsc, p - 1$.
    We consider two cases depending on $m$.

    First, suppose $m \ge 2n$. Then, $\min\{m - 1, 2j + 1\} = 2j + 1$ for every tooth subtree, so the total number of vertices covered by the chosen tooth subtrees is $(k^2 - p^2) + 1 + 3 + \dotsb + (2n - 1) = n^2 + k^2 - p^2$. Since $N \leq k^2$, the uncovered portion of the spine has at most $p^2 - n^2$ vertices distributed across at most $n + 1$ intervals. Thus, we satisfy the conditions necessary to use the following theorem:
    
    \begin{restatable}[Second Main Theorem in \cite{TT20}]{theorem}{pathforestcover}
    \label{lem:path_forest}
    For any path forest $G$ with $m$ components and at most $n^2 - (m-1)^2$ nodes, we have $b(G) \le n$.
\end{restatable}

    We give a constructive proof of the above theorem in~\Cref{app:path_forest}.
    
    Therefore, if the uncovered portion is nonempty, \Cref{lem:path_forest} covers it with the unused balls. Together with the balls assigned to each tooth, these cover the entire rake. 
    \Cref{fig:single_alternating} shows the chosen subtrees and the remaining paths.

    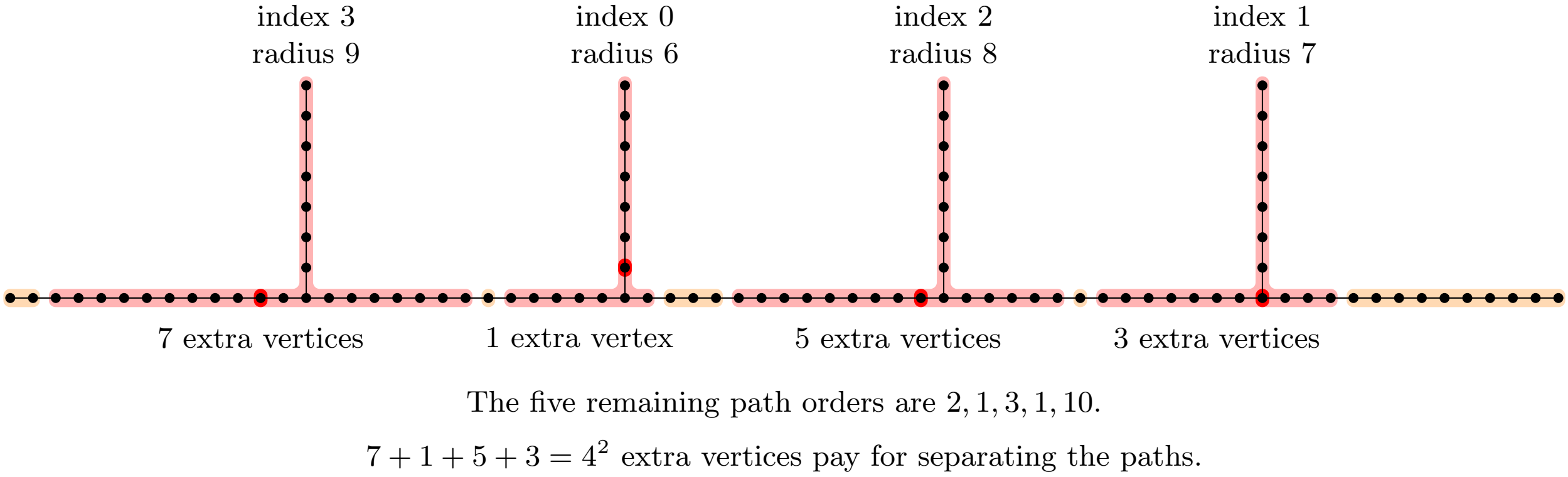
\begin{figure}[tbp]
    \centering
    \begin{tikzpicture}[x=0.24cm,y=0.32cm]
        \foreach \g/\leftend/\rightend in {13/2/20,27/22/28,41/32/46,55/48/58} {
            \fill[red!30,rounded corners=2pt]
                (\leftend-0.3,-0.3) -- (\rightend+0.3,-0.3) --
                (\rightend+0.3,0.3) -- (\g+0.3,0.3) -- (\g+0.3,7.3) --
                (\g-0.3,7.3) -- (\g-0.3,0.3) -- (\leftend-0.3,0.3) -- cycle;
        }
        \foreach \cx/\cy in {11/0,27/1,40/0,55/0} {
            \fill[red,rounded corners=2pt] (\cx-0.3,\cy-0.3) rectangle (\cx+0.3,\cy+0.3);
        }
        \foreach \leftend/\rightend in {0/1,21/21,29/31,47/47,59/68} {
            \fill[orange!30,rounded corners=2pt]
                (\leftend-0.3,-0.3) rectangle (\rightend+0.3,0.3);
        }
        \begin{scope}[shift={(13,0)}]
            \smallrake{13}{13}{13}{8}{4}
        \end{scope}
        \foreach \g/\j/\radius in {13/3/9,27/0/6,41/2/8,55/1/7}{
            \node[font=\footnotesize,align=center,above=3pt] at (\g,7) {index $\j$\\radius $\radius$};
        }
        \node[font=\footnotesize,below=5pt] at (11,0) {$7$ extra vertices};
        \node[font=\footnotesize,below=5pt] at (25,0) {$1$ extra vertex};
        \node[font=\footnotesize,below=5pt] at (39,0) {$5$ extra vertices};
        \node[font=\footnotesize,below=5pt] at (53,0) {$3$ extra vertices};
        \node[font=\footnotesize] at (34,-3.5)
            {The five remaining path orders are $2, 1, 3, 1, 10$.};
        \node[font=\footnotesize] at (34,-5.2)
            {$7 + 1 + 5 + 3 = 4^2$ extra vertices pay for separating the paths.};
    \end{tikzpicture}
    \caption{
    Disjoint tooth covers with indices $3, 0, 2, 1$, alternating from large to small.
    Here $n = 4$, $k = 10$, $h = 7$, and $a = b = c = 13$.
    Red marks the chosen subtrees, and orange marks the five remaining spine paths.
    The extra contributions $7, 1, 5, 3$ total $n^2 = 16$.
    The remaining paths have $17$ vertices in total, below the bound $p^2 - n^2 = 20$.}
    \label{fig:single_alternating}
\end{figure}

    Now, suppose $m < 2n$.
    The chosen tooth subtrees may supply fewer than $n^2$ extra vertices, so we cannot use \Cref{lem:path_forest}. Instead, similar to~\Cref{sec:paired_teeth}, we will cover the spine with the intervals generated by the tooth subtrees and the intervals given by the unused balls. 

    First, we observe that the tooth subtrees can be shifted to the right without impacting their coverage of the teeth and gates. For the tooth subtree given by the ball of radius $r = p + j$, the path from the tooth tip to the right endpoint has $m + 2j$ edges. Therefore, if we let $B = 2p - m$, we can extend this path by $B$ edges before exceeding $2r$. Since $2n < m \leq 2k - 2n$, we have $2n \leq k$, so $p = k - n \geq n$. Since $m < 2n$, this implies $B \geq 1$.
    
    We claim that the ball with radius $r$ will cover the subtree produced by shifting the original subtree's spine interval $u$ vertices to the right, $0 \leq u \leq B$, and keeping the tooth portion fixed. The gate remains inside of the shifted spine interval because the interval's original left reach satisfies 
    \begin{align*}
        L_j &= 2r - \max\{m - 1, 2j + 1\} \\
        &= 2p + 2j - \max\{m - 1, 2j + 1\}\\
        &= B + m + 2j - \max\{m - 1, 2j + 1\}\\
        &= B + m + 2j + \min\{1 - m, -1 - 2j\}\\
        &= B + \min\{m - 1, 2j + 1\} \ge B .
    \end{align*}
    After shifting, the spine interval has unchanged length, the path from the tooth tip to the left endpoint becomes shorter, and 
    the path from the tooth tip to the right endpoint still has at most $2r$ edges by our choice of $B$.
    Thus,~\Cref{lem:tree_center} guarantees that the ball of radius $r$ will cover the subtree composed of the tooth and the shifted interval.
    \Cref{fig:single_movement} compares the original and moved spine intervals with the tooth fixed.
    
    \begin{figure}[htbp]
    \centering
    \begin{tikzpicture}[scale=0.6]
        \begin{scope}
            \node[font=\small] at (-0.5,6.5) {(a) Original chosen interval};
            \fill[red!30,rounded corners=4pt]
                (-5.3,-0.3) -- (3.3,-0.3) -- (3.3,0.3) -- (0.3,0.3) --
                (0.3,5.3) -- (-0.3,5.3) -- (-0.3,0.3) -- (-5.3,0.3) -- cycle;
            \rake{6}{5}{6}{6}{1}

            \node[left=4pt,font=\footnotesize] at (0,2.8) {$h$};
            \draw[decorate,decoration={brace,mirror,amplitude=5pt}] (-5.5,-0.5) -- (-0.5,-0.5);
            \node[font=\scriptsize] at (-3,-1.1) {$L_j$};
            \draw[decorate,decoration={brace,mirror,amplitude=5pt}] (0.5,-0.5) -- (3.5,-0.5);
            \node[font=\scriptsize] at (2,-1.1) {$2j + 1$};
        \end{scope}
        \begin{scope}[shift={(15,0)}]
            \node[font=\small] at (-0.5,6.5) {(b) Move the interval right};
            \fill[red!30,rounded corners=4pt]
                (-4.3,-0.3) -- (4.3,-0.3) -- (4.3,0.3) -- (0.3,0.3) --
                (0.3,5.3) -- (-0.3,5.3) -- (-0.3,0.3) -- (-4.3,0.3) -- cycle;
            \draw[densely dotted] (-5,-0.4) -- (-5,0.6) (3,-0.4) -- (3,0.6);
            \rake{6}{5}{6}{6}{1}

            \node[left=4pt,font=\footnotesize] at (0,2.8) {$h$};
            \draw[decorate,decoration={brace,mirror,amplitude=5pt}] (-4.5,-0.5) -- (-0.5,-0.5);
            \node[font=\scriptsize] at (-2.5,-1.1) {$L_j - u$};
            \draw[decorate,decoration={brace,mirror,amplitude=5pt}] (0.5,-0.5) -- (4.5,-0.5);
            \node[font=\scriptsize] at (2.5,-1.1) {$2j + 1 + u$};
            \draw[-{Stealth[length=2mm]}] (-5,1.1) -- (-4,1.1)
                node[midway,above,font=\footnotesize] {$u$};
            \draw[-{Stealth[length=2mm]}] (3,1.1) -- (4,1.1)
                node[midway,above,font=\footnotesize] {$u$};
        \end{scope}
        \node[font=\footnotesize] at (7,-2.4)
            {$0 \le u \le B - 1$: the tooth stays fixed, and the total spine length stays fixed.};
    \end{tikzpicture}
    \caption{
    A chosen spine interval before and after a move to the right, with the tooth fixed.
    The dotted marks in (b) show the original endpoints.
    Both endpoints move by $u$, so the interval keeps its length while its left reach decreases.
    The permitted bound $u \le B$ keeps the new right reach at most $2r - m + 1$.
    A ball center is chosen for the highlighted subtree after the interval is placed.}
    \label{fig:single_movement}
\end{figure}
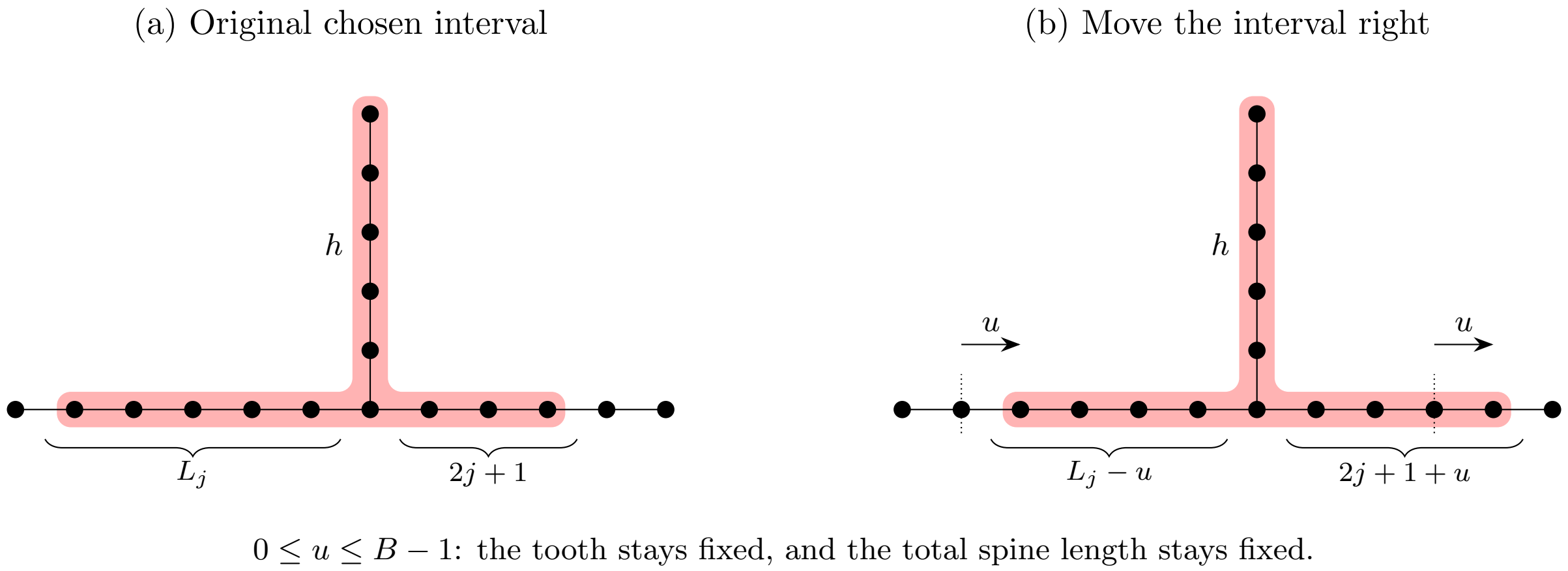

    Now, we take advantage of this shifting capacity to cover the spine with the tooth intervals and the unused balls. As discussed above, a tooth interval can be shifted by at most $B$ vertices without losing tooth and gate coverage. Thus, any unused balls placed on the spine should not displace the tooth intervals by more than $B$ vertices. To avoid this, we restrict the diameter of each unused ball of radius $r < p$ to
    \[
        D =\min\{2r + 1, B\}
    \]
    vertices. We now show that restricting diameters in this manner can still supply enough vertices to cover the spine.

    Only the $n$ largest unused balls require shortening; if $r < p - n$, the ball's diameter is less than $2p - 2n \le B$.
    For $0 \le j < n$, compare the unused radius $p - n + j$ with the tooth-covering radius $p + j$.
    If the smaller interval needs shortening, the number of vertices lost is
    \[
        2(p - n + j) + 1 - B = 2p - 2n + 2j + 1 - (2p - m) = m - 2n + 2j + 1.
    \]
    Since both $m - 1$ and $2j + 1$ are at most $2n - 1$, this loss is at most $\min\{m - 1, 2j + 1\}$,
    the number of extra vertices covered at that tooth.
    Therefore, the total reduction in vertices is at most the total extra coverage at the teeth.
    Hence, the restricted balls can still cover at least as many vertices as were originally uncovered.

    Next, we give an algorithm to cover the spine with restricted balls and tooth intervals. \cref{alg:single_spine} first retains just enough of the restricted balls to cover the originally uncovered vertices. It then places them in the gaps from left to right, shifting each tooth interval only when needed to avoid overlap.

    \begin{algorithm}[htbp]
        \small
        \caption{Covering the spine by shifting tooth intervals}
        \label{alg:single_spine}
        \SetKwInput{Input}{Input}
        \Input{The disjoint tooth intervals in spine order, unused balls of radii $0, \dotsc, p - 1$,
            and the permitted shift $B = 2p - m$}
        \If{the tooth intervals already cover the spine}{
            \textbf{return}
        }
        Fix an arbitrary order $O$ for the unused balls \\
        Restrict the diameter of each ball of radius $r$ in $O$ to $\min\{2r + 1, B\}$ \\
        Retain the shortest prefix of $O$ whose total restricted diameter is at least
        the number of originally uncovered spine vertices \\
        Shorten the last retained diameter, if necessary, so that this total equals
        the number of originally uncovered spine vertices \\
        \ForEach{tooth interval, from left to right}{
            \While{$O$ is nonempty and uncovered vertices remain before the current tooth interval}{
                Remove the next ball from $O$ \\
                Place it starting at the leftmost uncovered vertex \\
            }
            \If{a ball has been placed and it overlaps with the current tooth interval}{
                Shift the current tooth interval right until the overlap is eliminated \\
                If shifting the current tooth interval leads to overlap with the next tooth interval, shift the next tooth interval to eliminate overlap
            }
            Mark the current tooth interval as placed \\
        }
        Place all remaining balls in $O$ consecutively after the last tooth interval,
        using their restricted diameters \\
    \end{algorithm}

    \Cref{fig:single_greedy} shows how an inserted interval shifts both tooth intervals in a two-tooth example.

    \begin{figure}[tbp]
    \centering
    \begin{tikzpicture}[scale=0.59]
        \begin{scope}[shift={(0,5.2)}]
            \node[font=\small,anchor=west] at (0,3.3) {(a) Original tooth intervals};
            \foreach \g/\leftend/\rightend in {9/2/12,19/13/20} {
                \fill[red!30,rounded corners=4pt]
                    (\leftend-0.3,-0.3) -- (\rightend+0.3,-0.3) --
                    (\rightend+0.3,0.3) -- (\g+0.3,0.3) -- (\g+0.3,2.3) --
                    (\g-0.3,2.3) -- (\g-0.3,0.3) -- (\leftend-0.3,0.3) -- cycle;
            }
            \foreach \cx in {7,17} {
                \fill[red,rounded corners=4pt] (\cx-0.3,-0.3) rectangle (\cx+0.3,0.3);
            }
            \foreach \leftend/\rightend in {0/1,21/28} {
                \fill[blue!30,rounded corners=4pt]
                    (\leftend-0.3,-0.3) rectangle (\rightend+0.3,0.3);
            }
            \begin{scope}[shift={(9,0)}]
                \rake{9}{9}{9}{3}{2}
            \end{scope}
            \node[font=\footnotesize,above=3pt] at (9,2) {radius $5$};
            \node[font=\footnotesize,above=3pt] at (19,2) {radius $4$};
            \node[font=\footnotesize,below=6pt] at (7,0) {$[2, 12]$};
            \node[font=\footnotesize,below=6pt] at (16.5,0) {$[13, 20]$};
        \end{scope}

        \node[font=\small,anchor=west] at (0,3.3) {(b) Consecutive placement};
        \foreach \g/\leftend/\rightend in {9/5/15,19/16/23} {
            \fill[red!30,rounded corners=4pt]
                (\leftend-0.3,-0.3) -- (\rightend+0.3,-0.3) --
                (\rightend+0.3,0.3) -- (\g+0.3,0.3) -- (\g+0.3,2.3) --
                (\g-0.3,2.3) -- (\g-0.3,0.3) -- (\leftend-0.3,0.3) -- cycle;
        }
        \foreach \cx in {10,20} {
            \fill[red,rounded corners=4pt] (\cx-0.3,-0.3) rectangle (\cx+0.3,0.3);
        }
        \foreach \leftend/\rightend/\cx in {0/4/2,24/28/26} {
            \fill[orange!30,rounded corners=4pt]
                (\leftend-0.3,-0.3) rectangle (\rightend+0.3,0.3);
            \fill[orange,rounded corners=4pt] (\cx-0.3,-0.3) rectangle (\cx+0.3,0.3);
        }
        \begin{scope}[shift={(9,0)}]
            \rake{9}{9}{9}{3}{2}
        \end{scope}
        \node[font=\footnotesize,above=3pt] at (9,2) {radius $5$};
        \node[font=\footnotesize,above=3pt] at (19,2) {radius $4$};
        \node[font=\footnotesize,below=6pt,text=orange] at (2,0) {$r = 3$};
        \node[font=\footnotesize,below=6pt] at (10,0) {$[5, 15]$};
        \node[font=\footnotesize,below=6pt] at (19.5,0) {$[16, 23]$};
        \node[font=\footnotesize,below=6pt,text=orange] at (26,0) {$r = 2$};
        \node[font=\footnotesize] at (14,-1.6)
            {Both tooth intervals move $3$ vertices right; no interval is inserted between them.};
    \end{tikzpicture}
    \caption{
    Consecutive interval placements on a rake with $n = 2$, $k = 6$, $m = 3$, and $a = b = c = 9$.
    Red marks the tooth covers and orange marks intervals from smaller balls;
    blue in (a) marks the originally uncovered spine.
    Here $B = 5$.
    In (a), exactly two originally uncovered vertices precede each tooth interval.
    In (b), five orange vertices precede each tooth interval,
    so both tooth intervals start three vertices farther right.
    Radius $2$ covers the final five vertices; radii $0$ and $1$ are unused.
    Brackets give inclusive spine coordinates.
}
    \label{fig:single_greedy}
\end{figure}
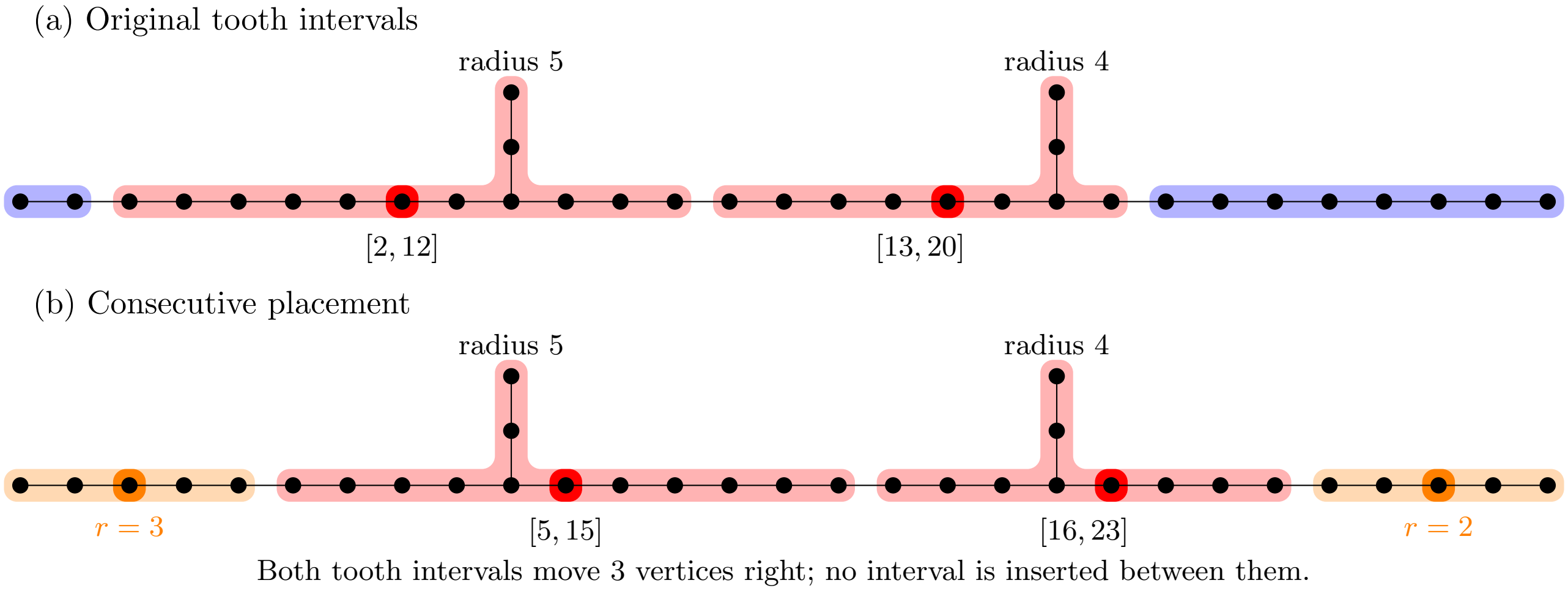

    If every ball in $O$ is placed after the algorithm is complete, the spine must be fully covered. By construction, the sum of diameters in $O$ is equal to the number of originally uncovered spine vertices. The algorithm places balls in $O$ on the spine without overlap. Hence, combined with the vertices covered by the tooth intervals, the balls in $O$ must cover the spine.

    Since $O$ contains only diameter-restricted balls, each tooth interval is shifted by at most $B$ vertices, so tooth and gate coverage is preserved. Note that if tooth intervals overlap during the algorithm's execution, their overlap must have been initiated by a shift due to placement of balls from $O$ because the tooth intervals are disjoint in their original positions. Thus, if a tooth interval is shifted right to avoid overlap with another tooth interval, this shift is also bounded by $B$.

    We also note that the balls in $O$ cannot run out before the entire spine is covered. The algorithm ensures that there is no overlap between placed balls and tooth intervals. Therefore, if all of the balls in $O$ are placed, the sum of vertices covered by the balls and the vertices covered by the tooth intervals is equal to the cardinality of the spine. 

    Thus, combined with the covering of the tooth subtrees, the algorithm gives a covering for the entire rake. 
\end{proof}

    \section*{AI Usage}
    The authors initially proved~\Cref{thm:path_forest} and~\Cref{thm:main} for the cases of $c = 1, 2$ without AI assistance.
    We then used GPT-6 Astra to extend~\Cref{thm:main} to all $c$.
    The text in the paper was written collaboratively between the humans authors and GPT-6.
    The authors are responsible for all content in the paper.
    
    {\small
        \bibliographystyle{alphaurl}
        \bibliography{ian}
    }

    \appendix
    \crefalias{section}{appendix}
    
    \section[Arbitrary radii on an ordinary caterpillar]
        {Arbitrary radii on an ordinary caterpillar}
    \label{app:caterpillar}

The tooth-shortening construction from \cref{sec:tooth_shortening} can leave an ordinary caterpillar with a nonconsecutive set of unused radii.
The following lemma covers this remainder whenever those radii have enough total capacity.
We extend the terminal-deletion approach for ordinary caterpillars in~\cite{HKT20}
to this type of prescribed-radius question, studied in~\cite{BBBCKPR23}.

\begin{lemma}[Arbitrary radii on an ordinary caterpillar]
    \label{lem:arbitrary_caterpillar}
    Let $C$ be an ordinary caterpillar and let $S$ be a finite set of distinct nonnegative integer radii.
    If
    \[
        \abs{C} \le \sum_{r \in S} (2r + 1),
    \]
    then balls with radii in $S$ cover $C$.
\end{lemma}

\begin{proof}
    We proceeds by induction on $|S|$. We aim to cover a subtree of size at least $2r + 1$ on the left end of $C$ with a ball of radius $r$, and delete that subtree. An empty graph requires no balls.
    If $S=\{r\}$, then $|C|\le 2r+1$, so a radius-$r$
    ball covers $C$ by \cref{lem:tree_center}.

    Now suppose $|S|\ge 2$. We will show that some
    radius $r\in S$ covers a terminal subtree containing
    at least $2r+1$ vertices, leaving an ordinary
    caterpillar that can be covered by induction.

    Let $x_0,x_1,\ldots,x_\ell$ be a longest path in $C$. Every vertex outside
    this path is a leaf attached to some $x_i$ with
    $1\le i\le \ell-1$. If $\ell\le 2r$ for some
    $r\in S$, then a radius-$r$ ball covers all of $C$
    by \cref{lem:tree_center}. Thus, we may assume that
    \[
        \ell>2r
        \qquad\text{for every }r\in S.
    \]

    Let $p$ be the smallest index such that $x_p$ has
    an off-spine leaf, taking $p=\infty$ if no such
    vertex exists. Since the radii in $S$ are distinct,
    at most one radius satisfies $2r=p$. As $|S|\ge 2$,
    we may choose $r\in S$ such that $2r\ne p$.

    We construct a terminal subtree $T$ in one of
    two ways.

    If $p>2r$, let $T$ be the path
    $x_0,x_1,\ldots,x_{2r}$. Since no off-spine leaves
    are attached to these vertices, $T$ has exactly
    $2r+1$ vertices and diameter $2r$.

    Otherwise, $p<2r$. Let $T$ consist of the spine
    vertices $x_0,x_1,\ldots,x_{2r-1}$ together with
    all their attached leaves. Since $p<2r$, at least
    one such leaf is included, so
    \[
        |T|\ge 2r+1.
    \]
    Furthermore, every path in $T$ has at most $2r$
    edges. Indeed, a path with at most one off-spine
    endpoint contains at most $2r-1$ spine edges
    and one leaf edge. A path with two off-spine
    endpoints contains at most $2r-2$ spine edges
    and two leaf edges, since neither leaf is
    attached to $x_0$. Thus,
    \[
        \operatorname{diam}(T)\le 2r.
    \]

    In either case, $T$ contains at least $2r+1$
    vertices and has diameter at most $2r$. By
    \cref{lem:tree_center}, a radius-$r$ ball covers $T$.

    Delete $T$ from $C$, and let $C'$ denote the
    remaining graph. Since $T$ contains an initial
    segment of the spine together with all leaves
    attached to its vertices, $C'$ is an ordinary
    caterpillar or is empty. Moreover,
    \begin{align*}
        |C'| =|C|-|T|\le \sum_{s\in S}(2s+1)-(2r+1) =\sum_{s\in S\setminus\{r\}}(2s+1).
    \end{align*}
    By the inductive hypothesis, the remaining
    radii in $S\setminus\{r\}$ cover $C'$.
    Together with the radius-$r$ ball covering $T$,
    these balls cover all of $C$.
\end{proof}

    \section[Two-ball covers of two-tooth rakes]
        {Two-ball covers of two-tooth rakes}
    \label{app:two_teeth}

\twoteeth*

\begin{proof}[Proof of~\Cref{lem:two_teeth}]
    Let $G = R(e, c - e, c, m, 2)$, so that
    \[
        |G|=2m+c+e+(c-e)=2(m+c).
    \]
    Let $P$ be a longest path in $G$, of length $\ell$.
    If $\ell \le 2 r_1$, then the radius-$r_1$ ball covers
    $G$ by \cref{lem:tree_center}.

    Otherwise, $\ell > 2 r_1$. Since $2 r_1 \ge r_1 + r_2 \ge m+c-1$, the path $P$ must pass through both gates; any
    path containing at most one gate has length at most
    $m+c-1$.

    At each gate, $P$ contains the longer of the tooth
    and the endpoint spine segment, leaving at most one branch
    outside $P$. Let $h_u$ and $h_v$ be the lengths of
    these two branches, and label the endpoints of $P$
    by $u$ and $v$ so that $h_u \le h_v$.
    Since $G$ is a tree, $|G|-1=\ell+h_u+h_v$.

    Place the radius-$r_2$ center at distance $r_2$ from $u$
    along $P$, and the radius-$r_1$ center at distance $r_1$
    from $v$ along $P$. These centers lie in this order
    since $\ell>2r_1\ge r_1+r_2$. Their balls cover all of $P$
    because
    \[
        (2r_2+1)+(2r_1+1)
        \ge 2(m+c)=|G| \ge \ell+1.
    \]

    Suppose some vertex $x$ outside $P$ is not covered.
    Let $w$ be the vertex where the branch containing
    $x$ meets $P$, and let $h=\dist(w,x)$.

    Since $P$ is a longest path, $h\le \min\{\dist(u,w),\dist(v,w)\}$. Thus, if $w$ lies between $u$ and the radius-$r_2$ center, then $x$ is covered by the radius-$r_2$ ball.
    Similarly, if $w$ lies between the radius-$r_1$ center
    and $v$, then $x$ is covered by the radius-$R$ ball.

    Therefore, $w$ must lie strictly between the two
    centers. Since $x$ is missed by both balls, we have
    \[
        \dist(u,x)>2r_2,
        \qquad
        \dist(v,x)>2r_1.
    \]

    If $x$ belongs to the branch on the $v$ side,
    then its distance from $v$ is at most the sum of
    the tooth height and the endpoint tail length.
    Hence,
    \[
        \dist(v,x)
        \le m-1+c
        \le r_1+r_2
        \le 2r_1,
    \]
    a contradiction.

    Otherwise, $x$ belongs to the branch on the $u$
    side. Since $h\le h_u\le h_v$, we have
    \begin{align*}
        \dist(u,x)+\dist(v,x)
        =\ell+2h
        \le \ell+h_u+h_v
        =|G|-1.
    \end{align*}
    On the other hand, since both balls miss $x$,
    \begin{align*}
        \dist(u,x)+\dist(v,x)
        \ge (2r_2+1)+(2r_1+1)
        \ge 2(m+c)
        =|K|,
    \end{align*}
    a contradiction. Thus, every vertex of $G$ is covered by the two balls.
\end{proof}

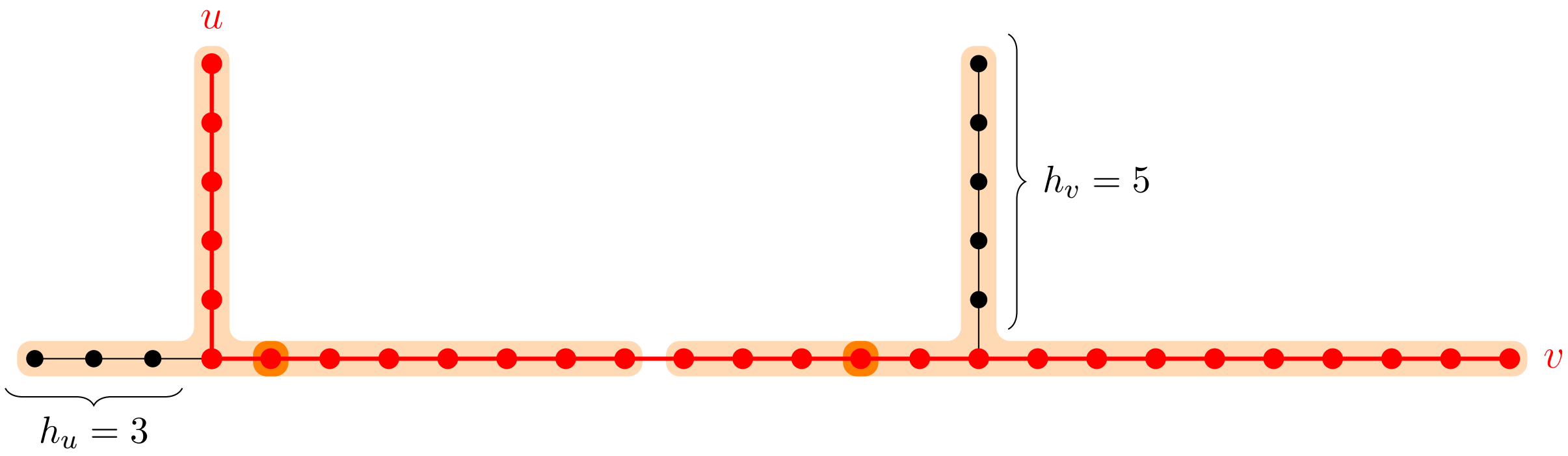
\begin{figure}[htbp]
    \centering
    \begin{tikzpicture}[scale=0.6]

        \fill[orange!30, rounded corners=4pt] (-3.3,-0.3) -- (7.3,-0.3) -- (7.3,0.3) -- (0.3,0.3) -- (0.3,5.3) -- (-0.3,5.3) -- (-0.3,0.3) -- (-3.3,0.3) -- cycle;
        \fill[orange,rounded corners=4pt] (0.7,-0.3) -- (0.7,0.3) -- (1.3,0.3) -- (1.3,-0.3) -- cycle;

        \fill[orange!30,rounded corners=4pt] (7.7,-0.3) -- (22.3,-0.3) -- (22.3,0.3) -- (13.3,0.3) -- (13.3,5.3) -- (12.7,5.3) -- (12.7,0.3) -- (7.7,0.3) -- cycle;
        \fill[orange,rounded corners=4pt] (10.7,-0.3) -- (11.3,-0.3) -- (11.3,0.3) -- (10.7,0.3) -- cycle;

        \rake{3}{9}{12}{6}{2}
        \foreach \i in {0,...,5} { \node[v,minimum size=6pt, color=red] at (0,\i) {}; }
        \foreach \j in {0,...,22} { \node[v,minimum size=6pt, color=red] at (\j,0) {}; }
        \draw[very thick,red] (0,5) -- (0,0) -- (22,0);
        \node[red] at (0,5.75) {\large $u$};
        \node[red] at (22.75,0) {\large $v$};

        \draw[decorate,decoration={brace,mirror,amplitude=5pt}] (-3.5,-0.5) -- (-0.5,-0.5);
        \node at (-2,-1.25) {$h_u = 3$};

        \draw[decorate,decoration={brace,mirror,amplitude=5pt}] (13.5,0.5) -- (13.5,5.5);
        \node at (15,3) {$h_v = 5$};
    \end{tikzpicture}
    \caption{Here, we illustrate the 2-ball cover of the rake $R(3,9,12,6,2)$ with balls of radii $r_1 = 11$ and $r_2 = 6$. The longest path $P$ is highlighted in red and has length $\ell = 27$. The vertices $u$ and $v$, defined in the proof are labeled, as are the lengths $h_u$ and $h_v$. Placing the radius-$11$ ball $11$ vertices from $v$ along $P$ and placing the radius-$6$ ball $6$ vertices from $u$ along $P$ covers the entire rake.}
    \label{fig:two_tooth_rake}
\end{figure}
    \section[Path-forest covers]{Path-forest covers}
    \label{sec:additional}\label{app:path_forest}

\def\cst{c^\ast}
\def\lst{l^\ast}
In this section, we prove the following theorem about the burning number of path forests.
This was originally proved by Tan and Teh~\cite{TT20}, but our proof gives a different algorithm
for constructing a burning sequence of length $k$.

\begin{theorem}
    \label{thm:path_forest}
    For any path forest $G$ with $s$ components and at most
    $k^2 - (s-1)^2$ vertices, we have $b(G) \le k$.
\end{theorem}

We use $k$ for the number of available balls and $s$ for the number of path components.
For each path $P_i$, let $p_i = \abs{V(P_i)}$ be its number of vertices.
We identify each ball by its radius, so radius $r$ has path capacity $2r + 1$. 

\Cref{alg:path_forest} provides an algorithm for burning path forests with $s$ paths $P_1$, \dots,
    $P_s$.
The algorithm iteratively allocates balls to paths,
where $C_i$ is the set of radii allocated to cover path $P_i$.
Each path is fully covered before moving on to the next one,
and we say that $t_i$ is the allocation step at which path $P_i$ is covered. Note that all \textbf{foreach} loops process path indices in increasing order.

\Cref{alg:path_forest} splits the set of paths into a set of ``large'' paths $U$ and a set of ``small'' paths $L$. In the first for loop, we assign one ball to each path $P_i \in U$, covering as many paths as possible with the unused ball of diameter closest to the path's length. In the second loop, we continue covering $P_i \in U$ by pairing the largest unused ball with the smallest unused ball such that the sum of their diameters least exceeds the path's length. In the third loop, we assign the unused ball of diameter closest to the path's length to as many paths $P_i \in L$ as possible. Finally, in the fourth loop, for any uncovered paths remaining, we arbitrarily assign unused balls to each path until it is covered.

\begin{algorithm}[p]
    \small
    \SetKwInput{Input}{Input}
    \Input{A path forest $G$ consisting of $s$ paths $P_1$, \dots, $P_s$ with at
        most $k^2-(s-1)^2$ total vertices,
        where $p_i = \abs{V(P_i)} < 2k - 1$}
    Sort the paths in increasing order so that $p_1 \le
        \dots
        \le p_s$ \\
    $L \gets \{i \mid p_i < k\}$ and $U =
        \{i
        \mid p_i \ge k\}$ \\
    $S \gets \{0, \dotsc, k - 1\}$ \tcp{Available radii}
    $C_1, \dots, C_{s} \gets \emptyset$ \tcp{$C_i$ is the set of
        radii assigned to path $P_i$}
    $t \gets 1$ \tcp{$t$ is the current allocation step} 
    $t_1, \dots, t_s \gets 0$ \tcp{$t_i$ is the step at which path $P_i$ is covered}
    \ForEach{$i \in U$}{ \label{line:for_U_single}
    \If{$S = \emptyset$ \text{or} $\max_{j \in S} (2j + 1) < p_i$}{
        \textbf{break}
    }
        $r \gets \min\{j \in S \mid (2j + 1) \ge p_i\}$
            \label{line:U_single_choose} \\
        $C_i \gets \{r\}$ \label{line:cover_U_single} \\
        $S \gets S \setminus \{r\}$ \\
        $t_i \gets t$ \\
        $t \gets t+1$
    }
    \ForEach{$i \in U$}{ \label{line:for_U_double}
    \If{$C_i = \emptyset$}{
        \If{$S = \emptyset$ \text{or} $\max_{j \in S} (2j + 1) < k$}{ \label{line:U_double_if}
        \textbf{break}
        }
        $R \gets \max S$ \label{line:pick_max} \\
        $r \gets \min\{j \in S \mid (2R + 1) + (2j + 1) \ge
            p_i\}$ \label{line:l_U_double}\\
        $C_i \gets \{R, r\}$ \label{line:cover_U_double}\\
        $S \gets S \setminus \{R, r\}$ \\
        $t_i \gets t$ \\
        $t \gets t+1$
    }
    }
    \ForEach{$i \in L$}{ \label{line:for_L_U_1}
        \If{$S = \emptyset$ \text{or} $\max_{j \in S} (2j + 1) < p_i$}{ \label{line:L_U_break}
        \textbf{break}
        }
        $r \gets \min\{j \in S \mid (2j + 1) \ge p_i\}$
            \label{line:L_U_single_choose}\\
        $C_i \gets \{r\}$ \label{line:cover_L_U_single} \\
        $S \gets S \setminus \{r\}$ \\
        $t_i \gets t$ \\
        $t \gets t+1$
    }
    \ForEach{$i \in L \cup U$}{ \label{line:for_L_U_2}
    \If{$C_i = \emptyset$}{
        \While{$\sum_{j \in C_i} (2j + 1) < p_i$}{ \label{line:L_U_while}
        Let $r$ be an arbitrary element of $S$ \\
            $C_i \gets C_i \cup \{r\}$ \label{line:cover_L_U_multiple} \\
            $S \gets S \setminus \{r\}$
        }
        $t_i \gets t$ \\
        $t \gets t+1$
    }
    }
    \caption{Path forest burning}
    \label{alg:path_forest}
\end{algorithm}

We now prove a series of lemmas that establish the properties that arise
after each for loop in \Cref{alg:path_forest} burns a subset of paths $P_i$ in the forest.
We will maintain that at each allocation step $t_i$, we cover path $P_i$
so that $0 \le \sum_{j \in C_i} (2j + 1) - p_i \le 2t_i - 1$.

Since $\sum_{j \in C_i} (2j + 1)$ is the sum of radii used to cover path $P_i$,
we can interpret $\sum_{j \in C_i} (2j + 1) - p_i$ as being the amount of extra capacity assigned to $P_i$ beyond that needed to cover the path of length $p_i$.
Since we have at least $(s - 1)^2$ units of extra capacity,
this bound limits the total excess for the first $s - 1$ paths covered to
$\sum_{t=1}^{s-1}(2t - 1) = (s - 1)^2$, leaving enough capacity to cover the final path.

\begin{lemma}
    \label{lem:step1}
    For each path $P_i$ covered on line~\ref{line:cover_U_single},
    we have $0 \le \sum_{j \in C_i} (2j + 1) - p_i \le
        2t_i - 1$.
\end{lemma}
\begin{proof}
    Assume that we are at some iteration $i$ of the for loop on line~\ref{line:for_U_single},
    where we have chosen a radius $r$ at line~\ref{line:U_single_choose}.
    Let $r^\ast = \min\{j \in \{0, \dotsc, k - 1\} \mid (2j
        + 1) \ge p_i\}$ be the smallest
    (possibly unavailable) radius whose path capacity is
        at least $p_i$.
    Clearly, we must have $(2r^\ast + 1) - p_i \le 1$, so
    \begin{equation}
        \label{eqn:step_1}
        (2r + 1) - p_i \le (2r + 1) - (2r^\ast + 1) + 1.
    \end{equation}
    At this point in the execution of the algorithm, each path is covered by at most one ball,
    and $r$ is the smallest available radius whose path
        capacity is at least $p_i$,
    so we have $r - r^\ast \le t_i - 1$, implying that $(2r + 1) - (2r^\ast + 1) \le 2(t_i - 1)$.
    Combining with~\cref{eqn:step_1}, we have
    \[
        (2r + 1) - p_i \le 2t_i - 1.
    \]
    It is also clear that $(2r + 1) \ge p_i$ by construction.
\end{proof}

\begin{lemma}
    \label{lem:step2}
    For each path $P_i$ covered on line~\ref{line:cover_U_double},
    we have $0 \le \sum_{j \in C_i} (2j + 1) - p_i \le
        2t_i - 1$.
\end{lemma}

\begin{proof}
    Assume that we are at some iteration $i$ of the for loop on line~\ref{line:for_U_double}
    where we have chosen a radius $R$ at line~\ref{line:pick_max}.
    We argue by induction that the radius $r$ chosen at each iteration is
        in fact the smallest suitable radius
    $r^\ast = \min\{j \in \{0, \dotsc, k - 1\}
        \mid
        (2j + 1) \ge p_i - (2R + 1)\}$. The first loop stopped because no available ball could cover the next path in $U$.
    Since path orders do not decrease and the largest available radius cannot increase, $2R + 1 < p_i$.
    Between successive iterations of the loop on line~\ref{line:for_U_double}, $R$ decreases and $p_i$ does not decrease,
    so $p_i - (2R + 1)$ increases by at least two.

    Since $p_i < 2k - 1$ and we have from line~\ref{line:U_double_if}
    that $\max_{j \in S} (2j + 1) \ge k$, we must have $p_i - (2R + 1) < k - 1$.
    Thus, the smallest suitable radius $r^\ast$
        satisfies $(2r^\ast + 1) \le k-1$.
    Since paths covered on line~\ref{line:cover_U_single} had order at least
        $k$,
    radius $r^\ast$ was not used in the loop on
        line~\ref{line:for_U_single}.
    Furthermore, the increase in $p_i - (2R + 1)$ guarantees that $r^\ast$ was not the smallest suitable radius at any previous iteration. It was also not the largest available radius in a previous iteration since those radii have path capacity at least $k$.
    Thus, by the inductive hypothesis, $r^\ast$ must be available. We note that its path capacity is less than that of $R$, so the two chosen radii are distinct.
    This implies $r = r^\ast$ and $(2R + 1) + (2r
        +
        1) - p_i \le 1$.
    By construction, we also have $(2R + 1) + (2r + 1) \ge p_i$.
\end{proof}

\begin{lemma}
    \label{lem:circle_disjoint}
    At the beginning of each iteration of the for loop on line~\ref{line:for_L_U_1}, for any $i
        \in S$
    and radii $j < q < i$ such that $j,
        q
        \not\in S$, the balls with radii $j$ and $q$
            are
        not assigned to the same path.
\end{lemma}
\begin{proof}
    Suppose for the sake of contradiction that at the beginning of the first iteration of
    the for loop on line~\ref{line:for_L_U_1}, there exist an $i \in S$ and
        radii $j, q \not\in S$,
    $j < q < i$ such that $j, q \in C_f$ for some
        $f \in [s]$.

    Prior to the first iteration of the for loop on line~\ref{line:for_L_U_1}, line~\ref{line:cover_U_double}
    is the only point in \cref{alg:path_forest} where a path $P_f$ is assigned more than one
        ball.
    Thus, since $j, q \in C_f$, lines~\ref{line:pick_max}
        through~\ref{line:cover_U_double}
    give that $C_f$ is of the form $\{R, r\}$,
    where $R = \max S$ and $r
        = \min\{j \in S \mid (2R + 1) + (2j + 1) \ge p_f\}$.
    Thus, $q$ was equal to $\max S$ when radius $q$ was
        assigned to $C_f$.
    However, we had $i \in S$ during the assignment of radius $q$ and
        $q < i$, meaning that we have reached a contradiction.

    After each iteration of the for loop on line~\ref{line:for_L_U_1},
    the desired property will continue to hold because we assign exactly one ball to each path.
\end{proof}

\begin{lemma}
    \label{lem:step3}
    For each path $P_i$ covered on line~\ref{line:cover_L_U_single},
    we have $0 \le \sum_{j \in C_i} (2j + 1) - p_i \le
        2t_i - 1$.
\end{lemma}
\begin{proof}
    Assume that we are at some iteration $i$ of the for loop on line~\ref{line:for_L_U_1},
    where we have chosen a radius $r$ at
        line~\ref{line:L_U_single_choose}.
    Let $r^\ast = \min\{j \in \{0, \dotsc, k - 1\} \mid (2j
        + 1) \ge p_i\}$ be the smallest
    (possibly unavailable) radius whose path
        capacity is at least $p_i$.
    Clearly we must have $(2r^\ast + 1) - p_i \le 1$, so
    \begin{equation}
        \label{eqn:step_2}
        (2r + 1) - p_i \le (2r + 1) - (2r^\ast + 1) + 1.
    \end{equation}
    By the choice of $r$, every radius $j$ with $r^\ast \le j < r$ has already been assigned.
    Since $r$ is available, \Cref{lem:circle_disjoint} shows that these radii were assigned to distinct paths.
    Since balls are only assigned to fully covered paths,
    we must have $r - r^\ast \le t_i - 1$, implying that $(2r + 1) - (2r^\ast + 1) \le 2(t_i - 1)$.
    Combining with~\cref{eqn:step_2}, we have
    \[
        (2r + 1) - p_i \le 2t_i - 1.
    \]
    It is also clear that $(2r + 1) \ge p_i$ by construction.
\end{proof}

\begin{lemma}
    \label{lem:no_large_circle}
    At the beginning of the first iteration of the for loop on line~\ref{line:for_L_U_2}, $(2j + 1) < k$ for every $j \in S$.
\end{lemma}

\begin{proof}
    In the for loop on line~\ref{line:for_U_double}, line~\ref{line:U_double_if} guarantees that the loop iterates
    until no $j \in S$ satisfies $(2j + 1) \geq k$, or every
        $P_i$
        such that $i \in U$ has been covered.
    If the loop iterates until no $j \in S$ satisfies $(2j + 1)
        \geq k$, we are done.

    In the case where every $P_i$ such that $i \in U$ has been covered and $\max_{j \in S} (2j + 1) \geq k$,
    the for loop on line~\ref{line:for_L_U_1} only iterates through paths in $L$.
    Note that if $(2j + 1) \ge k$, then $(2j + 1) \ge p_i$
        for all $i \in L$.
    Thus, after the for loop on line~\ref{line:for_L_U_1} terminates,
    either every $P_i$ is covered, or we have $(2j + 1) < k$ for all $j \in S$ due to line~\ref{line:L_U_break}.
\end{proof}

\begin{lemma}
    \label{lem:step4}
    For each path $P_i$ covered during the while loop on line~\ref{line:L_U_while},
    we have 
    \[
        0 \le \sum_{j \in C_i} (2j + 1) - p_i \le
        2t_i - 1.
    \]
\end{lemma}

\begin{proof}
    Assume that we are at some iteration $i$ of the for loop on line~\ref{line:for_L_U_2},
    where $C_i \neq \emptyset$.
    We first show that for every $j \in S$, we have $(2j +
        1)
        \le 2t_i - 1$.
    Let $A = \{j \in \{0, \dotsc, k - 1\} \mid (2j + 1) \ge k\}$.
    By~\cref{lem:no_large_circle}, we have for every $j \in S$ that $(2j + 1) < k$.
    Thus every radius in $A$ must have been previously used by the algorithm to cover a
        path.
    We further claim that each radius in $A$ must be assigned to a distinct
        path.
    Clearly, at most one ball is used to cover a path
    in lines~\ref{line:cover_U_single} and~\ref{line:cover_L_U_single}.
    In~\Cref{lem:step2}, we argued that
    the radius $r$ chosen on line~\ref{line:l_U_double} satisfies
        $(2r + 1) < k$.
    Thus, each radius in $A$ must be assigned to a distinct path.
    This implies
    \[
        t_i \ge \abs{A} \ge \ceil{\frac{k}{2}},
    \]
    so $2t_i - 1 \ge k - 1$.
    Since $(2j + 1) < k$ for each $j \in S$, we also have
        $(2j + 1) \le 2t_i - 1$ for each $j \in S$.

    It is clear that after the termination of the while loop on line~\ref{line:L_U_while}, we have
    \[
        \sum_{j \in C_i} (2j + 1) -
            p_i
        \le \max_{j \in S} (2j + 1) \le 2t_i - 1
    \]
    as desired.
    To show that $\sum_{j \in C_i} (2j + 1) \ge p_i$, note that by~\cref{lem:step1,lem:step2,lem:step3} and the inequality above, we have for every $q$ with $0 < t_q < t_i$ that $\sum_{j \in C_q} (2j + 1) - p_q \le 2t_q - 1$, so
    \begin{align*}
        \sum_{\{q \mid 0 < t_q < t_i\}}
            \left(\sum_{j \in C_q} (2j + 1) - p_q\right)
            &\le \sum_{\{q \mid 0 < t_q < t_i\}} (2t_q - 1), \\
        \sum_{\{q \mid 0 < t_q < t_i\}}\sum_{j \in C_q} (2j + 1)
            &\le (t_i - 1)^2 + \sum_{\{q \mid 0 < t_q < t_i\}} p_q \\
            &\le (t_i - 1)^2 + k^2 - (s - 1)^2 - p_i \\
            &\le k^2 - p_i.
    \end{align*}
    Here the completed paths have allocation steps $1, \dotsc, t_i - 1$, and $t_i \le s$.
    Thus we have
\begin{align*}
        \sum_{j \in S} (2j + 1) &= k^2 -
            \sum_{\{q \mid 0 < t_q < t_i\}}
            \sum_{j \in C_q} (2j + 1) \\
        &\ge k^2 - (k^2 - p_i)
        = p_i.
    \end{align*}
    Since the sum of the remaining path capacities at the
        $i$th
        iteration is enough to cover $P_i$,
    we have $\sum_{j \in C_i} (2j + 1) \ge p_i$.
\end{proof}

We now combine the previous lemmas to prove \cref{thm:path_forest}.
\begin{proof}[Proof of \cref{thm:path_forest}]
    Let $G$ be a path forest with $s$ paths $P_1$, \dots, $P_s$, and at most
        $k^2 - (s-1)^2$ vertices.
    If there exists a path $P_i$ with order $p_i \ge 2k-1$,
    then let $G'$ be the path forest with paths $P'_1$, \dots, $P'_s$,
    where $P'_j = P_j$ for $j \neq i$, and path $P'_i$ has order $p_i
        -
        (2k-1)$.
    Note that $G'$ has $s$ paths if $p_i > 2k - 1$, or $s - 1$ paths if $p_i = 2k - 1$, and
    \[
        k^2-(s-1)^2-(2k-1) = (k-1)^2 - (s-1)^2
    \]
    total vertices.
    Letting $k' = k-1$, we see that if $b(G') \le k'$, then
        $b(G) \le k$.
    Repeating this process, we can assume without loss of generality that every path in $G$ has
        order $p_i < 2k-1$.

    We now claim that running~\cref{alg:path_forest} on $G$ produces a cover using each radius at most once.
    First, we can see that since each radius is immediately removed from
        $S$ after being allocated,
    each radius is allocated to at most one set $C_i$.
    Furthermore, by~\cref{lem:step1,lem:step2,lem:step3,lem:step4}, for every $i \in [s]$,
    we have $\sum_{j \in C_i} (2j + 1) - p_i \ge 0$.
    Thus, for every path $P_i$, we can appropriately place the balls
        with
        radii in $C_i$ to cover $P_i$,
    giving $b(G) \le k$ by~\Cref{lem:ball_cover}.
\end{proof}

    \section{Tightness}\label{app:tightness}

The bound in~\Cref{thm:main} is tight when a rake is a path, but it can also be tight
when the rake has many long teeth and every path contains only a small fraction of its vertices.
We give such a family with a fixed number of vertices between consecutive gates.

\subsection[A tight family]{A tight family}

\begin{proposition}
    \label{prop:tight_rakes}
    For each $t \ge 4$, the rake $R(1, 1, 2, t - 2, t)$ has order $t^2$ and burning number $t$.
\end{proposition}
\begin{proof}
    The $t$ teeth have order $t - 2$, the $t - 1$ gaps each have two vertices,
    and the two endpoint tails each have one vertex.
    Thus the rake has $t(t - 2) + 2(t - 1) + 2 = t^2$ vertices,
    and~\Cref{thm:main} gives a cover in $t$ rounds.

    To rule out $t - 1$ rounds, consider the $t$ tooth tips.
    Two different tips are at distance at least
    \[
        2(t - 3) + 3 = 2t - 3.
    \]
    No ball of radius at most $t - 2$ can contain two of them,
    since any two vertices in such a ball are at distance at most $2t - 4$.
    The $t - 1$ balls of radii $0, 1, \dotsc, t - 2$ therefore cannot cover all $t$ tips.
    By~\Cref{lem:ball_cover}, the burning number is exactly $t$.
\end{proof}

\end{document}